\documentclass[11pt]{article}
\usepackage{graphicx,xurl}
\usepackage{amsmath,amssymb,amsfonts,amsthm,mathtools}
\usepackage[T1]{fontenc}\usepackage{lmodern,microtype}\usepackage[hidelinks]{hyperref}
\theoremstyle{plain}
\newtheorem{theorem}{Theorem}[section]
\newtheorem{lemma}[theorem]{Lemma}
\newtheorem{proposition}[theorem]{Proposition}
\newtheorem{corollary}[theorem]{Corollary}
\theoremstyle{remark}
\newtheorem{remark}[theorem]{Remark}
\numberwithin{equation}{section}
\newcommand{\PP}{\mathbb P}
\newcommand{\EE}{\mathbb E}
\newcommand{\R}{\mathbb R}
\newcommand{\cA}{\mathcal A}
\newcommand{\cB}{\mathcal B}
\newcommand{\cC}{\mathcal C}
\newcommand{\cE}{\mathcal E}
\newcommand{\cF}{\mathcal F}
\newcommand{\cH}{\mathcal H}
\newcommand{\cI}{\mathcal I}
\newcommand{\cL}{\mathcal L}
\newcommand{\cP}{\mathcal P}
\newcommand{\cR}{\mathcal R}
\newcommand{\cT}{\mathcal T}
\newcommand{\cV}{\mathcal V}
\newcommand{\ybar}{y_{\mathrm{bar}}}
\newcommand{\yrel}{y_{\mathrm{rel}}}
\newcommand{\yout}{y_{\mathrm{out}}}
\newcommand{\lc}{\lambda_{\mathrm c}}
\newcommand{\lr}{\lambda_{\mathrm r}}

\hypersetup{pdftitle={On scalar autonomous stochastic differential equations with arbitrarily slow convergence rates for adaptive strong approximation},pdfauthor={Yongyuan Qiao, Chunbin Li, Wanrong Cao}}

\begin{document}
	\title{On scalar autonomous stochastic differential equations with arbitrarily slow convergence rates for adaptive strong approximation}

	\author{%
		Yongyuan Qiao \quad Chunbin Li \quad
		Wanrong Cao\thanks{%
			E-mail addresses: \mbox{Qiaoyongyuan@seu.edu.cn} (Y.~Qiao),
			\mbox{lichunbin@seu.edu.cn} (C.~Li),
			\mbox{wrcao@seu.edu.cn} (W.~Cao, corresponding author).}\\[0.5em]
		\small School of Mathematics, Southeast University, Nanjing 211189, China
	}
	\date{}
	\maketitle\enlargethispage{\baselineskip}
	\begin{abstract}
		Given any positive sequence \(\varepsilon_n\to0\), we construct
		a one-dimensional autonomous stochastic differential equation
		with a bounded \(C^\infty\) drift coefficient and a strictly
		positive \(C^\infty\) diffusion coefficient bounded together
		with all its derivatives, such that the solution \(X\) satisfies
		\[
		\inf_{\mathbb{E}N\le n}\mathbb{E}|X_1-U|
		\ge\varepsilon_n,\qquad n\ge1,
		\]
		where the infimum is taken over all adaptive algorithms
		(possibly randomized) with output \(U\) and number \(N\)
		of evaluations of the driving Brownian motion.
		In particular, this work gives a positive answer to the question
		posed for fixed evaluation times by M\"uller-Gronbach
		and Yaroslavtseva (2024)~\cite{survey}.

		For the corresponding problem in dimensions \(d\ge2\),
		the constructions of Jentzen et al.~(2016)~\cite{jentzen2016}, Gerencs\'er
		et al.~(2017)~\cite{gerencser2017} and Yaroslavtseva (2017)~\cite{yaradaptive} use a state component as a clock to control
		the dynamics. In the scalar autonomous setting, neither
		additional state components nor explicit time dependence
		in the coefficients are available. We instead use the spatial
		position of the solution itself to govern the transitions
		between different phases of the dynamics. Specifically,
		we introduce infinitely many narrow wells into the drift
		coefficient, with asymptotically exponential exit times.
		Small unobserved fluctuations of the Brownian path can
		determine whether the solution remains confined or escapes
		and moves away; using a coupling of Brownian motions,
		we turn this sensitivity to unobserved noise into the
		desired lower bound. Adding components with zero coefficients yields the same lower bound in
		every dimension $d\ge2$; for adaptive algorithms, such lower bounds were
		previously available only in dimensions $d\ge4$.
	\end{abstract}

	\section{Introduction}\label{sec:intro}

	Consider a scalar autonomous stochastic differential equation (SDE)
	\begin{equation}\label{eq:sde}
		dX_t=a(X_t)\,dt+b(X_t)\,dW_t,\qquad
		X_0=0,\qquad t\in[0,1],
	\end{equation}
	with drift coefficient \(a:\R\to\R\), diffusion coefficient
	\(b:\R\to\R\) and one-dimensional standard Brownian motion \(W\).
	Assume that \eqref{eq:sde} has a unique strong solution \(X\).
	We consider adaptive algorithms for approximating \(X_1\) that
	use at most \(n\) evaluations of \(W\) on average.
	Both the choice of the next evaluation time and the decision
	to stop may depend on the previous observations and on an
	independent random seed \(\xi\).
	We show that the minimal \(L^1\)-error of such algorithms can
	decay arbitrarily slowly as \(n\to\infty\) even when \(a\) and
	\(b\) are smooth and bounded and \(b\) is globally Lipschitz
	continuous.

	Upper bounds with positive convergence orders are known under a wide
	range of assumptions. For SDEs with globally Lipschitz continuous coefficients, the
	Euler--Maruyama scheme achieves a strong convergence order of at
	least \(1/2\) \cite{kloedenplaten}.
	Under further regularity conditions, asymptotically optimal
	methods have been developed for approximation of the solution
	path \cite{hmr2000,mg2002} and of the solution at a single time
	\cite{mg2004}.
	For related results on stochastic heat equations,
		see~\cite{mr2007}.
	{In dimension one, positive convergence orders are known
		under much weaker regularity assumptions on the drift
		coefficient.}
	For scalar SDEs with additive Brownian noise, strong Euler rates
	are known for H\"older drifts~\cite{bdg2021} and for drifts of
	fractional Sobolev regularity~\cite{ns2021,dgl2023}.
	Even if the drift coefficient is discontinuous, a transformed
	quasi-Milstein scheme attains strong order \(3/4\) under suitable
	piecewise regularity and nondegeneracy assumptions~\cite{mgy2022}.

	Polynomial lower error bounds have also been established
		for scalar SDEs.
	For SDEs with non-Lipschitz coefficients, Hefter et al.
	(2019)~\cite{hhm} established a lower error bound of order
	\(n^{-1}\) under local regularity and nondegeneracy conditions,
	even for adaptive algorithms using at most \(n\) evaluations
	of \(W\) on average.
	Lower bounds for terminal approximation based on evaluations of \(W\)
	at fixed times have also been proved for scalar equations with additive
	noise and either a piecewise smooth drift with a jump~\cite{ellinger2024}
	or a drift of fractional Sobolev regularity~\cite{emy2026}.
For Cox--Ingersoll--Ross processes with dimension parameter
\(\delta\in(0,2)\), the \(L^1\) convergence order for terminal
approximation on equidistant grids is at most
\(\delta/2\)~\cite{hefterjentzen}.
	See \cite{survey} for a survey of strong approximation of SDEs
	with non-Lipschitz drift coefficients.

	{The positive results above rely on global Lipschitz
	continuity of the coefficients or on nondegeneracy of the diffusion
	coefficient.}
	Smoothness and boundedness of the coefficients alone, however,
	do not guarantee a positive algebraic convergence order.
	Hairer et al. (2015) constructed a four-dimensional SDE with
	smooth bounded coefficients such that the Euler--Maruyama
	scheme converges without any positive algebraic order
	\cite{hhj2015}.
	Jentzen et al. (2016) further showed that, for any prescribed
	positive sequence tending to zero, the minimal mean absolute
	error based on \(n\) evaluations of \(W\) at fixed times can
	be bounded from below by this sequence in dimensions \(d\ge4\)
	\cite{jentzen2016}.
	Gerencs\'er et al. (2017) extended this result to dimensions
	two and three \cite{gerencser2017}.
	In both constructions, a single equation yields the prescribed
	lower bound for all \(n\).
	M\"uller-Gronbach and Yaroslavtseva (2024)~\cite{survey} asked
	whether the same lower bound holds in dimension one when
	\(a\) and \(b\) are smooth and bounded and \(b\) is globally
	Lipschitz continuous.

	In many situations, adaptive algorithms are known to
	achieve substantially higher convergence orders than
	algorithms using fixed evaluation times.
	For instance, adaptive schemes for discontinuous drift include an Euler--Maruyama
	method~\cite{nss2019} and a scalar method of strong order one in the
	expected number of Brownian observations~\cite{yaro2022},
	whereas the order \(3/4\) is in general optimal for fixed
	evaluation times~\cite{coupling2023,ellinger2024}.
	For the squared Bessel process of dimension one, adaptive
	sampling attains any algebraic order, compared with the optimal
	order \(1/2\) on equidistant grids~\cite{hefterherzwurm}.
	In a seven-dimensional example of M\"uller-Gronbach and
	Yaroslavtseva (2018)~\cite{adaptivegap}, the minimal error
	based on fixed evaluation times decays more slowly than any
	negative power of \(n\), whereas an adaptive method achieves
	order one by adjusting the number of evaluations to the
	observed path.
	However, adaptivity does not prevent arbitrarily slow convergence in general. Yaroslavtseva (2017)~\cite{yaradaptive}
	established arbitrarily slowly decaying lower error bounds
	for adaptive algorithms in dimension four under an expected
	evaluation budget.
	In view of the scalar examples above, one might still hope
	that adaptive sampling rules out arbitrarily slow convergence
	in dimension one.

	The multidimensional constructions in
		\cite{jentzen2016,gerencser2017,yaradaptive} assign different
		tasks to different components of the solution.
		In particular, one component serves as a clock to control
		the transitions between different phases of the dynamics.
		In dimension one, by contrast, no additional component is
		available for this purpose.
		Since the equation is autonomous, time-dependent coefficients cannot serve as
		a clock either.

	In this work, we use the spatial position of the solution itself as a
		clock to control the transitions between the phases of the dynamics.
		Based on this idea, we construct a one-dimensional autonomous equation
		for which arbitrarily slow convergence occurs even for adaptive algorithms.

	Our main result is the following lower bound (Theorem~\ref{thm:main}).
	For any positive sequence \(\varepsilon_n\to0\), there exist
	bounded coefficients \(a,b\in C^\infty(\R)\) such that
	\[
	\inf_{\EE N\le n}\EE|X_1-U|\ge\varepsilon_n,\qquad n\ge1,
	\]
	where the infimum is taken over all adaptive algorithms
	(possibly randomized) with output \(U\) and number \(N\)
	of evaluations of \(W\).
	The diffusion coefficient \(b\) is strictly positive on \(\R\)
	with \(\inf_{\R}b=0\) and has bounded derivatives of all orders.
	This gives an affirmative answer to the question of
		M\"uller-Gronbach and Yaroslavtseva~\cite{survey}.

	The same construction also yields a lower bound for
			the probability of a large error
			(Corollary~\ref{cor:tail}).
		More precisely, for any two further positive sequences
		\(s_n,v_n\to0\), the coefficients \(a,b\) can be chosen
		such that, in addition,
	\[
	\inf_{\EE N\le n}\PP(|X_1-U|\ge s_n)\ge v_n
	\qquad\text{for all sufficiently large }n.
	\]
	By adding components with zero coefficients, we obtain the
	same lower bounds in every dimension \(d\ge2\). To the best of our knowledge, no such lower bounds
		have previously been reported for adaptive algorithms
		in dimensions two and three.
	{We mention for completeness that a recent Zenodo
		deposit~\cite{he2026} claims an affirmative answer to the
		question of~\cite{survey}. The present work was carried
		out independently of this deposit.}

We now describe the construction and the proof of
	Theorem~\ref{thm:main} in more detail.
	First, we introduce infinitely many narrow wells into the drift
	coefficient (Fig.~\ref{fig:profiles}).
	Near the centre of each well, the diffusion coefficient is small.
	The width of each well is chosen such that the escape time has a
	nondegenerate exponential limit as the width tends to zero
	(Proposition~\ref{prop:clocks}{; cf.~\cite{williams,day1983}}).
	Small fluctuations of the Brownian path {can then determine} whether
	the solution stays in a well or escapes and moves away.

Second, we couple two Brownian motions \(W^1\) and \(W^2\) so that they agree at the evaluation times of the
	algorithm applied to \(W^1\) until it stops or completes its \(M\)-th
	evaluation.
	To this end, we set \(W^2=W^1\) until the solution driven by \(W^1\) reaches
	the centre \(r_j\) of the \(j\)-th well or until a fixed cutoff time, and divide the
	remaining time into \(2K\) intervals.
	On each interval containing one of the first \(M\) evaluation times in its
	interior, we keep \(W^2=W^1\). On all other intervals, we resample the Brownian bridges
	(Fig.~\ref{fig:coupling}).
	For related coupling arguments, see
	\cite{yaradaptive,hhm,coupling2023,ellingerlocal}.
	Let \(X^i\), \(U^i\) and \(N^i\) denote the solution, the output and the
	number of evaluations corresponding to \(W^i\), where both runs use the same
	random seed.
	If \(N^1\le M\), the second run receives the same observations as the first,
	and hence \(U^1=U^2\).
	Since \((\xi,W^1)\) and \((\xi,W^2)\) have the same law as \((\xi,W)\),
	the triangle inequality yields
	\[
	2\EE|X_1-U|
	=\EE|X_1^1-U^1|+\EE|X_1^2-U^2|
	\ge \EE\bigl[|X_1^1-X_1^2|\,\mathbf{1}_{\{N^1\le M\}}\bigr].
	\]
	We thus need a lower bound for the probability that the two
	terminal values are separated and an upper bound for
	\(\PP(N^1>M)\).

	The main difficulty in proving the separation estimate comes from adaptivity.
	An adaptive algorithm may try to locate the escape and refine its
	evaluations accordingly, so the choice of the intervals on which
	\(W^2=W^1\) depends on the observations already made.
	However, we retain the original Brownian bridges on at
	most \(M\) of the \(2K\) intervals.
	Each such interval is selected before its Brownian bridge
	is observed (Lemma~\ref{lem:reveal}).
	Since confinement fails on a single interval only with probability
	of order \(1/K\), the selected intervals contribute only a term of
	order \(M/K\).

	A further difficulty is that the resampling does not make the two
		Brownian motions independent: they still share the same increment
		over each interval.
On each resampled interval, we represent their increments by independent
Brownian motions with linear corrections.
After rescaling, these corrections amount to small constant
perturbations of the drift with high probability.
The exponential exit law holds uniformly under such perturbations.
Suppose that the solution reaches \(r_j\) by the cutoff time.
By comparison and this uniform exit law, we show that with probability bounded away
from zero, one solution escapes and moves away while the
other remains confined until time one.
On this event, \(|X_1^1-X_1^2|\ge c_j\) for some \(c_j>0\)
not depending on the width of the well
(Proposition~\ref{prop:local}).

	Finally, we choose \(M\) and the widths of the wells.
	Markov's inequality gives \(\PP(N^1>M)\le n/(M+1)\), and this bound has
	to be small compared with the probability of reaching \(r_j\) by the cutoff time.
	However, the width of the well depends on \(M\), and this arrival
	probability depends on the widths of the wells.
	We therefore establish a positive lower bound for the arrival
	probability, uniformly over all sufficiently small widths of the wells
	(Proposition~\ref{prop:arrival}).
	This allows us to choose \(M\) before fixing the width of the well.
	Each well then yields the desired lower bound for a finite range of
	values of \(n\), and a single equation covers all \(n\ge1\).

	The remainder of this article is organized as follows.
	Section~\ref{sec:main} introduces the class of algorithms
	and states the main results.
	Section~\ref{sec:construction} constructs the coefficients
	and proves the main results based on a separation estimate
	and an arrival estimate.
	Section~\ref{sec:clocks} establishes the exponential exit law.
	The separation and arrival estimates are proved in
	Sections~\ref{sec:coupling} and~\ref{sec:arrival}, respectively.
	Section~\ref{sec:discussion} discusses the assumptions on
	the coefficients and the observation model.

	\section{Algorithms and main results}\label{sec:main}

	In this section, we first establish a pathwise representation
	lemma for later use in the analysis.
	The next subsection introduces the class of adaptive algorithms
	under consideration and defines the corresponding minimal errors.
	Our main results are then stated in terms of these errors.

	Let \((\Omega,\cF,\PP)\) be a complete probability space on which
	\(W=(W_t)_{t\ge0}\) is defined. Unless otherwise specified,
	\((\cF_t)_{t\ge0}\) denotes the usual augmentation of the natural
	filtration of \(W\). If necessary, we enlarge the probability space
	and keep the same notation for the enlarged space.
	We write \(L^p\) for \(L^p(\Omega,\cF,\PP)\), \(p\ge1\), and
	\(\|f\|_\infty=\sup_{x\in\R}|f(x)|\) for a real-valued function \(f\)
	on \(\R\). The law of a random element \(Y\) is denoted by
	\(\mathcal L(Y)\), and its conditional law given a \(\sigma\)-field
	\(\mathcal G\), whenever it exists, by \(\mathcal L(Y\mid\mathcal G)\).
	The Borel \(\sigma\)-field of a topological space \(S\) is denoted by
	\(\mathcal B(S)\), and we use the convention \(\inf\varnothing=\infty\).

	For the analysis of SDEs driven by coupled Brownian motions
	and of solutions restarted at stopping times, we use
	the pathwise representation of Doss~\cite{doss}
	and Sussmann~\cite{sussmann}. Let \(C_0([0,\infty),\R)\) denote the space of continuous paths starting at zero, with the topology of uniform convergence on compact intervals.

	\begin{lemma}\label{lem:solution-map}
		Assume that \(a,b\in C^\infty(\R)\) and \(a,b,b'\) are bounded. Then there exists a continuous map
		\[
		\mathcal X:\R\times C_0([0,\infty),\R)\to C([0,\infty),\R)
		\]
		with the following properties.
		\begin{enumerate}
			\item[(i)] For every \(x\in\R\), \(t\ge0\) and \(w,\widehat w\in C_0([0,\infty),\R)\),
			\[
			\begin{aligned}
			&(w(s))_{s\in[0,t]}=(\widehat w(s))_{s\in[0,t]}\\
			&\quad\Longrightarrow\quad
			(\mathcal X(x,w)(s))_{s\in[0,t]}
			=(\mathcal X(x,\widehat w)(s))_{s\in[0,t]}.
			\end{aligned}
			\]

			\item[(ii)] If \(W\) is a standard Brownian motion with respect to a filtration \((\cF_t)_{t\ge0}\) satisfying the usual conditions and \(x_0\) is an \(\cF_0\)-measurable real-valued random variable, then \(X=\mathcal X(x_0,W)\) is the pathwise unique strong solution of
			\[
			dX_t=a(X_t)\,dt+b(X_t)\,dW_t,\qquad X_0=x_0,\qquad t\ge0.
			\]

			\item[(iii)] Under the assumptions of (ii), for every almost surely finite stopping time \(\tau\) with respect to \((\cF_t)_{t\ge0}\), the process \(\widetilde W=(W_{\tau+s}-W_\tau)_{s\ge0}\) is a standard Brownian motion independent of \(\cF_\tau\), and
			\[
			(X_{\tau+s})_{s\ge0}=\mathcal X(X_\tau,\widetilde W)\qquad\text{almost surely}.
			\]
		\end{enumerate}
	\end{lemma}

	\begin{proof}
		Apply \cite[Theorems~1, 2 and~8]{sussmann} to the
		Stratonovich form of the equation, with drift
		\(a-\frac12bb'\) and diffusion coefficient \(b\).
		The assumptions of these theorems are satisfied since
		\(a,b\in C^\infty(\R)\) and \(a,b,b'\) are bounded.
		The continuity of the solution map follows from continuous
		dependence on the initial value and the driving path, and
		(i) follows from uniqueness of the pathwise solution.
		Part~(ii) follows from the equivalence with the Stratonovich
		solution and pathwise uniqueness for locally Lipschitz
		coefficients \cite[Theorem~5.2.5]{karatzasshreve}.
		Part~(iii) follows from the strong Markov property of
		Brownian motion and pathwise uniqueness applied to the
		equation restarted at \(\tau\).
	\end{proof}

	Two consequences
	of this lemma will be used in the subsequent analysis. The first one
	concerns the conditional law of the solution after the stopping time
	$\tau$: in the setting of (iii), since $\widetilde W$ is independent
	of $\cF_\tau$, one has
	\[
	\mathcal L\big((X_{\tau+s})_{s\ge0}\mid\cF_\tau\big)
	=\left.\mathcal L\big(\mathcal X(y,W)\big)\right|_{y=X_\tau}
	\qquad\text{a.s.}
	\]
	The second one is the measurability of the driving path stopped at a
	hitting time. For a closed set $A\subseteq\R$, let
	$\tau_A(w)=\inf\{t\ge0:\mathcal X(0,w)(t)\in A\}$. Owing to the
	continuity of $\mathcal X$, the mappings $w\mapsto\tau_A(w)$ and
	$w\mapsto(w(t\wedge\tau_A(w)))_{t\ge0}$ are Borel measurable.

	\subsection{Adaptive algorithms and minimal errors}\label{sec:algorithms}

	To allow for randomized algorithms, we introduce a random seed \(\xi\), independent of \(W\), with values in a measurable space \((E,\mathcal S)\). A constant seed corresponds to a deterministic algorithm.
	To describe the information available after \(k\) evaluations, define the space of observation histories by
	\[
	\mathcal D_k=([0,1]\times\R)^k,\qquad k\ge1,
	\]
	and put \(\mathcal D_0=\{\varnothing\}\).
	An adaptive algorithm makes its decisions based only on the random seed and the observation history. More precisely, it is specified by three sequences of measurable maps, indexed by \(k\ge0\),
	\[
	\chi_k:E\times\mathcal D_k\to\{0,1\},\qquad
	\varphi_k:E\times\mathcal D_k\to[0,1],\qquad
	U_k:E\times\mathcal D_k\to\R,
	\]
	where \(E\times\mathcal D_k\) carries the \(\sigma\)-field \(\mathcal S\otimes\cB(\mathcal D_k)\); the value \(\chi_k=1\) means that the algorithm continues, and \(\chi_k=0\) that it stops. At the beginning, we set \(D_0=\varnothing\), whenever \(\chi_k(\xi,D_k)=1\) we set
	\[
	t_{k+1}=\varphi_k(\xi,D_k),\qquad D_{k+1}=\bigl(D_k,(t_{k+1},W_{t_{k+1}})\bigr).
	\]
	At the first decision to stop, the algorithm returns its approximation of \(X_1\). The number of evaluations and the output are
	\[
	N=\inf\{k\ge0:\chi_k(\xi,D_k)=0\},\qquad U=U_N(\xi,D_N),
	\]
	where \(\inf\varnothing=\infty\) and \(U\) is defined on \(\{N<\infty\}\) and the evaluation times need not be increasing or distinct. If \(\mu_\xi\) is the law of the seed and \(\mathbb W\) is Wiener measure on \(C_0([0,1],\R)\), then \((\xi,W)\) has law \(\mu_\xi\otimes\mathbb W\), and by Lemma~\ref{lem:solution-map} the joint law of \((\xi,W,X_1,N,U)\) is determined by the algorithm and the coefficients.

	For a given integer \(n\ge1\), we consider two conditions on the number of evaluations: \(\EE N\le n\) and \(N\le n\) almost surely. Note that the former condition already guarantees that the algorithm stops almost surely, we then define
	\begin{align}
		e_n^{\rm av}(a,b)&=\inf_{\EE N\le n}\EE|X_1-U|,\label{eq:info}\\
		e_n^{\rm as}(a,b)&=\inf_{N\le n\ \mathrm{a.s.}}\EE|X_1-U|.\notag
	\end{align}
	For comparison, the minimal \(L^1\)-error based on \(n\) evaluations of \(W\) at fixed time points is given by
	\[
	e_n^{\rm fix}(a,b)=
	\inf_{\substack{t_1,\ldots,t_n\in[0,1]\\
			U_n:\R^n\to\R\ \text{Borel measurable}}}
	\EE|X_1-U_n(W_{t_1},\ldots,W_{t_n})|.
	\]
	Evaluations at fixed time points are a special case of adaptive evaluations. We then have
	\[
	e_n^{\rm av}(a,b)\le e_n^{\rm as}(a,b)\le e_n^{\rm fix}(a,b),
	\]
	so that it suffices to establish a lower bound for \(e_n^{\rm av}(a,b)\).

	\subsection{Main results}\label{sec:results}

	We now show that the minimal error \(e_n^{\rm av}(a,b)\) can decay arbitrarily slowly even for smooth bounded coefficients.

	\begin{theorem}\label{thm:main}
		For every sequence of positive real numbers \(\{\varepsilon_n\}_{n\ge1}\) with \(\varepsilon_n\to0\), there exist bounded coefficients \(a,b\in C^\infty(\R)\) with \(b>0\) and \(\inf_{\R}b=0\) such that
		\[
		e_n^{\rm av}(a,b)\ge\varepsilon_n\qquad\text{for all }n\ge1.
		\]
		Moreover, \(\|b^{(k)}\|_\infty<\infty\) for every integer \(k\ge1\), so that \(b\) is globally Lipschitz continuous.
	\end{theorem}

	Note that the same pair of coefficients \(a,b\) works for all \(n\) and that the sequence \((\varepsilon_n)\) need not be monotone.

	\begin{remark}\label{rem:consequences}
		By the monotonicity of \(L^p\)-norms, the lower bound in Theorem~\ref{thm:main} also holds for the \(L^p\)-error of the same equation, i.e.,
		\[
		\inf_{\EE N\le n}\bigl(\EE|X_1-U|^p\bigr)^{1/p}\ge\varepsilon_n
		\qquad\text{for all }p\in[1,\infty),\ n\ge1.
		\]
		In particular, the choice \(\varepsilon_n=1/\log(n+1)\) yields an equation for which no positive algebraic convergence order can be achieved.

		Note, however, that the minimal errors tend to zero for any fixed pair of coefficients satisfying the assumptions of Lemma~\ref{lem:solution-map}. Since \(a,b\) are bounded, we have \(X_1\in L^2\). Moreover, by Lemma~\ref{lem:solution-map}, \(X_1\) is a measurable function of the Brownian path on \([0,1]\). By the continuity of \(W\) and the martingale convergence theorem,
		\[
		\EE\bigl[X_1\mid W_{2^{-k}},W_{2\cdot2^{-k}},\ldots,W_1\bigr]
		\longrightarrow X_1\qquad\text{in }L^2
		\]
		as \(k\to\infty\). Each conditional expectation admits a representation as a Borel function of \(2^k\) evaluations of \(W\), so we have \(e_n^{\rm fix}(a,b)\to0\), and the same holds for \(e_n^{\rm as}(a,b)\) and \(e_n^{\rm av}(a,b)\).
	\end{remark}

	In addition to the lower bound for the \(L^1\)-error, the same construction also allows us to obtain a lower bound for the probability of a large error.

	\begin{corollary}\label{cor:tail}
		Given any positive sequences \(\varepsilon_n,s_n,v_n\to0\), the coefficients in Theorem~\ref{thm:main} can be chosen such that, in addition,
		\[
		\inf_{\EE N\le n}\PP(|X_1-U|\ge s_n)\ge v_n
		\]
		for all sufficiently large \(n\).
	\end{corollary}

	Note that
	\[
	\EE|X_1-U|\ge s_n\PP(|X_1-U|\ge s_n).
	\]
	By choosing \(s_n=v_n=\sqrt{\varepsilon_n}\) in Corollary~\ref{cor:tail}, we recover the lower bound of Theorem~\ref{thm:main} for all sufficiently large \(n\). The probability estimate thus provides a stronger asymptotic lower bound in the sense that both the error threshold and the probability of exceeding it may decay arbitrarily slowly.

	\begin{remark}\label{rem:coefficients}
		If \(a'\) were bounded, both \(a\) and \(b\) would be globally Lipschitz continuous, and the Euler--Maruyama scheme would achieve a strong convergence order of at least \(1/2\) \cite[Theorem~10.2.2]{kloedenplaten}. This would exclude an arbitrarily slowly decaying lower bound such as \(1/\log(n+1)\). In our construction, \(a'\) is unbounded.  We will also discuss the condition of at most linear growth of \(a'\) in Section~\ref{sec:linear-growth}.
	\end{remark}

	\section{Construction of the coefficients and proof of the main results}\label{sec:construction}
	In this section, we construct the coefficients \(a,b\) and state
	two key estimates: Proposition~\ref{prop:local} on the separation
	of two coupled solutions and Proposition~\ref{prop:arrival} on
	the probability of reaching the centre of a well.
	Using these estimates, we prove Theorem~\ref{thm:main} and
	Corollary~\ref{cor:tail}.
	The two propositions are proved in Sections~\ref{sec:coupling}
	and~\ref{sec:arrival}, respectively.

	\subsection{Local coefficients and rescaling}\label{sec:profiles}

	Let \(r\in\R\) and \(h>0\), and consider coefficients of the form
	\[
	a(x)=f\Bigl(\frac{x-r}{h}\Bigr),\qquad b(x)=\sqrt h
	\]
	on a neighbourhood \(\cI\) of \(r\),where \(f:\R\to\R\) is a bounded mapping of class \(C^\infty\). For convenience in the subsequent analysis, we rescale both time and space by \(h\).

	Let \(\sigma\) be an almost surely finite stopping time with respect to the augmented natural filtration \((\cF_t)_{t\ge0}\) of \(W\). On the event \(\{X_\sigma\in\cI\}\), the rescaled process \(Z_s=(X_{\sigma+hs}-r)/h\) satisfies
	\begin{equation}\label{eq:micro}
		Z_s=Z_0+\int_0^s f(Z_v)\,dv+B_s,\qquad
		B_s=\frac{W_{\sigma+hs}-W_\sigma}{\sqrt h}
	\end{equation}
	up to its first exit from the rescaled neighbourhood. The strong Markov property and Brownian scaling imply that \(B\) is a standard Brownian motion independent of \(\cF_\sigma\).

	We will consider two choices of \(f\) in \eqref{eq:micro}, one that confines the solution near zero and the other that allows it to escape to the right. To define these drifts, let \(\rho\in C^\infty(\R)\) satisfy
	\[
	\begin{gathered}
		\rho=0\ \text{on }(-\infty,0],\qquad
		\rho=1\ \text{on }[1,\infty),\\
		\rho'>0\ \text{on }(0,1),\qquad
		\rho(1-s)=1-\rho(s)\quad(s\in\R).
	\end{gathered}
	\]
	One possible choice is \(\rho(s)=e^{-1/s}/(e^{-1/s}+e^{-1/(1-s)})\) for \(0<s<1\).

	We first define the {confining drift} by
	\[
	m(z)=1-2\rho\Bigl(\frac{z+1}{2}\Bigr).
	\]
	The function \(m\) belongs to \(C^\infty(\R)\) and satisfies \(m(-z)=-m(z)\), \(m'\le0\) and \(zm(z)<0\) for \(z\ne0\), so that the drift points towards zero on both sides. It also satisfies \(m=1\) on \((-\infty,-1]\) and \(m=-1\) on \([1,\infty)\).

\begin{figure}[t]
		\centering
		\includegraphics[width=\linewidth]{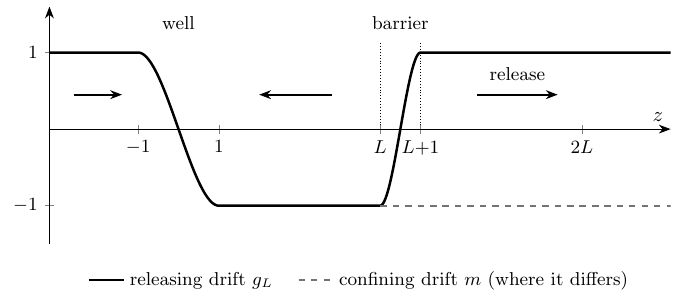}
		\caption{The confining drift \(m\) and the releasing drift \(g_L\)
			in the rescaled coordinates.}
		\label{fig:profiles}
	\end{figure}

	To allow the solution to move away from zero to the right, we modify \(m\) beyond a level \(L>2\). We define the \emph{releasing drift} \(g_L\) and choose the spatial scale \(h\) by
	\begin{equation}\label{eq:clock-profile}
		g_L(z)=m(z)+2\rho(z-L),\qquad h=e^{-2L}.
	\end{equation}
	The function \(g_L\) agrees with \(m\) on \((-\infty,L]\), increases
	from \(-1\) to \(1\) on \([L,L+1]\) and equals \(1\) on
	\([L+1,\infty)\). In particular, \(g_L\) is negative on
	\((0,L+\tfrac12)\) and positive on \((L+\tfrac12,\infty)\). We also have
	\(m\le g_L\) on \(\R\). We call the interval \([L,L+1]\) the
	\emph{barrier}; the two drifts are shown in Fig.~\ref{fig:profiles}.

	In the original coordinates, the barrier is \([r+hL,r+h(L+1)]\), whose width \(h\) and distance \(hL\) from \(r\) both tend to zero as \(L\to\infty\). The choice \(h=e^{-2L}\) ensures that the hitting times of certain levels have nondegenerate limits in the original time variable. More precisely, the first hitting time of \(L\) under \(m\) and that of \(2L\) under \(g_L\) for the processes started at zero converge in distribution to nondegenerate exponential random variables as \(L\to\infty\) when multiplied by \(h\); see Proposition~\ref{prop:clocks}.

	\subsection{Construction of the global coefficients}\label{sec:coefficients}

	We now extend the local coefficients to the whole real line. The drift near each point \(r_j\) will be defined in terms of \(g_{L_j}\), and the diffusion coefficient will be constant on an interval containing \(r_j\). For \(j\ge1\), let
	\[
	r_j=10j,\qquad d_j=2^{-j-20},\qquad
	\cI_j=[r_j-d_j,r_j+2d_j],
	\]
	where the interval \(\cI_j\) is chosen so that the drift equals \(1\) and the diffusion coefficient remains constant over a distance of order \(d_j\) to the right of the barrier. We also refer to \(\cI_j\) as the platform of the \(j\)-th well. For the moment, we only require that \(L_j>2\) and \(h_j=e^{-2L_j}\) satisfy \(2h_jL_j<d_j/4\), and the values of \(L_j\) will be fixed in Section~\ref{sec:proof-main}.

	\textbf{The drift coefficient.} Define \(a:\R\to\R\) by
	\[
	a(x)=
	\begin{cases}
		g_{L_j}\Bigl(\dfrac{x-r_j}{h_j}\Bigr),
		& x\in\cI_j,\quad j\ge1,\\[4pt]
		1, & x\notin\displaystyle\bigcup_{j\ge1}\cI_j.
	\end{cases}
	\]
	By the properties of \(g_{L_j}\), we have \(a(x)=1\) for \(x\in\cI_j\setminus[r_j-h_j,r_j+h_j(L_j+1)]\). The condition \(2h_jL_j<d_j/4\) ensures that \([r_j-h_j,r_j+h_j(L_j+1)]\subset\cI_j^\circ\), so \(a\) is smooth across the endpoints of \(\cI_j\).
	\begin{figure}[t]
		\centering
		\includegraphics[width=\linewidth]{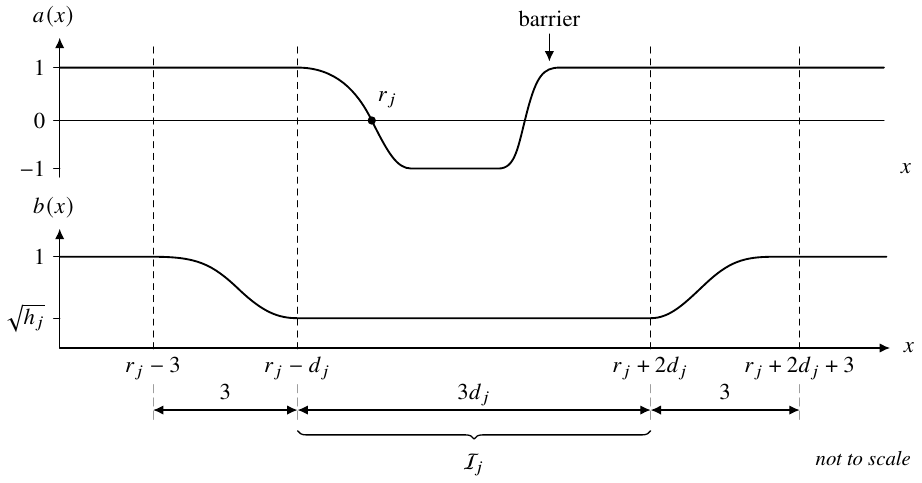}
		\caption{The drift and diffusion coefficients near the
			\(j\)-th well (not to scale).}
		\label{fig:layout}
	\end{figure}

	\textbf{The diffusion coefficient.} To construct \(b\) satisfying \(b=\sqrt{h_j}\) on \(\cI_j\) for every \(j\ge1\) and \(\|b'\|_\infty\le1/2\), we first introduce a smooth transition function \(\psi:\R\to[0,1]\). Let \(\omega\) be a smooth probability density supported in \([-1/2,1/2]\) and positive on \((-1/2,1/2)\), and define
	\[
	\psi(s)=\int_{-\infty}^s
	\Bigl(\tfrac12\mathbf 1_{[1/2,5/2]}*\omega\Bigr)(y)\,dy.
	\]
	The function \(\psi\) belongs to \(C^\infty(\R)\) and satisfies \(\psi'>0\) on \((0,3)\), \(\|\psi'\|_\infty\le1/2\), \(\psi=0\) on \((-\infty,0]\) and \(\psi=1\) on \([3,\infty)\). In particular, \(\psi>0\) on \((0,\infty)\), and all its derivatives of positive order vanish at \(0\) and \(3\).

	We then define \(b:\R\to\R\) by
	\[
	b(x)=
	\begin{cases}
		\sqrt{h_j}+(1-\sqrt{h_j})\psi\bigl(\operatorname{dist}(x,\cI_j)\bigr),
		& \operatorname{dist}(x,\cI_j)\le3,\quad j\ge1,\\
		1, & \text{otherwise}.
	\end{cases}
	\]
	The function \(b\) is well defined, since the intervals
	\(\{x:\operatorname{dist}(x,\cI_j)\le3\}\) are pairwise
	disjoint by \(r_j+2d_j+3<r_{j+1}-d_{j+1}-3\). As the derivatives of
	\(\psi\) vanish at \(0\) and \(3\), \(b\) is smooth across the
	endpoints of \(\cI_j\) and across the points at distance three from
	\(\cI_j\).

	By the above construction, \(a,b\in C^\infty(\R)\) and, for every choice of \(L_j\) satisfying the above conditions,
	\begin{equation}\label{eq:coef-bounds}
		\begin{gathered}
			|a|\le1,\qquad 0<b\le1,\\
			\|b^{(k)}\|_\infty\le\|\psi^{(k)}\|_\infty\quad\text{for all }k\ge1,
			\qquad \|b'\|_\infty\le\tfrac12.
		\end{gathered}
	\end{equation}
	The diffusion
	coefficient near the intervals \(\cI_j\) is shown in
	Figure~\ref{fig:layout}.

	\subsection{Separation and arrival estimates}\label{sec:props}

	To obtain a lower error bound, we couple two Brownian motions so that
	the corresponding runs of an arbitrary algorithm receive the same
	observations up to a fixed integer \(M\), while the terminal values of the two solutions differ
	with positive probability.

	The separation  estimate in this section uses only the
	local form of the coefficients near a given point \(r\). In this
	estimate, \(a,b\) are not necessarily the coefficients constructed in
	Section~\ref{sec:coefficients}. For \(r\in\R\), \(d\in(0,1/32)\) and
	\(L>2\), consider bounded coefficients \(a,b\in C^\infty(\R)\) with
	\(b\) globally Lipschitz continuous and
	\begin{equation}\label{eq:local-coef}
		a(x)=g_L\Bigl(\frac{x-r}{h}\Bigr),\qquad
		b(x)=\sqrt h,\qquad x\in[r-d,r+2d],
	\end{equation}
	where \(h\) and \(g_L\) are given by \eqref{eq:clock-profile}. For the
	solution \(X\) of \eqref{eq:sde}, let
	\[
	\sigma=\inf\{t\ge0:X_t=r\}\wedge\tfrac14,\qquad
	\cP=\bigl(\sigma,(W_{t\wedge\sigma})_{t\in[0,1]}\bigr).
	\]
	When \(W\) is replaced by a standard Brownian motion \(W^i\), we denote
	the corresponding quantities by \(X^i,\sigma^i\) and \(\cP^i\). For a
	random seed \(\xi\) and a given algorithm applied to \((\xi,W^i)\), let
	\(N^i\) and \(D_k^i\) denote the number of evaluations and the
	observation histories, respectively.

	\begin{proposition}\label{prop:local}
		There exists a constant \(c_0>0\), depending only on \(m\) and
		\(\rho\), such that for every \(d\in(0,1/32)\) and every integer
		\(M\ge1\), there exists \(L_0(d,M)>2\) with the following property.
		Let \(L\ge L_0(d,M)\) and \(r\in\R\), and let \(a,b\) satisfy
		the above assumptions. For any given algorithm, one can construct
		on a common probability space a random seed \(\xi\) and two
		standard Brownian motions \(W^1,W^2\) such that
		\begin{enumerate}
			\item[(i)] both pairs \((\xi,W^1)\) and \((\xi,W^2)\) have the
			law of \((\xi,W)\), and \(\cP^1=\cP^2\) almost surely;
			\item[(ii)] \(N^1\wedge M=N^2\wedge M\) and
			\[
			D_k^1=D_k^2,\qquad
			\chi_k(\xi,D_k^1)=\chi_k(\xi,D_k^2)
			\]
			for all \(0\le k\le N^1\wedge M\), almost surely;
			\item[(iii)]
			\begin{equation}\label{eq:local-separation}
				\PP\bigl(|X_1^1-X_1^2|\ge d/2\,\big|\,\cP^1,\xi\bigr)\ge c_0
				\qquad\text{a.s. on }\{X^1_{\sigma^1}=r\}.
			\end{equation}
		\end{enumerate}
	\end{proposition}

	The coefficients constructed in Section~\ref{sec:coefficients} satisfy
	\eqref{eq:local-coef} with \(r=r_j\), \(d=d_j\) and \(L=L_j\), so that
	Proposition~\ref{prop:local} applies whenever \(L_j\ge L_0(d_j,M)\).
	This threshold does not depend on the remaining parameters \(L_i\),
	\(i\ne j\). To use the separation estimate, we also need a positive
	lower bound for the probability that the solution reaches \(r_j\) by
	time \(1/4\), uniformly over all sufficiently large choices of the
	\(L_i\).

	\begin{proposition}\label{prop:arrival}
		There exist sequences \(\{\Lambda_j\}_{j\ge1}\) and \(\{p_j\}_{j\ge1}\) with \(\Lambda_j>2\) and \(p_j>0\), depending only on the widths \(\{d_i\}_{i\ge1}\) and the functions \(m,\rho,\psi\), such that the following holds. For every choice of \(L_i\ge\Lambda_i\), \(i\ge1\), we have \(2h_jL_j<d_j/4\) for all \(j\ge1\), and the solution of \eqref{eq:sde} with the coefficients defined in Section~\ref{sec:coefficients} satisfies
		\[
		\PP\bigl(X_t=r_j\text{ for some }t\in[0,1/4]\bigr)\ge p_j
		\qquad\text{for every }j\ge1.
		\]
	\end{proposition}

	\subsection{Proof of the main results}\label{sec:proof-main}

	We now use the preceding two propositions to derive lower bounds for the approximation error. Proposition~\ref{prop:local} guarantees that the outputs of the two runs agree on the event that the algorithm stops within \(M\) evaluations.

	\begin{lemma}\label{lem:sep-to-error}
		Under the assumptions of Proposition~\ref{prop:local}, suppose that \(\PP(X_\sigma=r)\ge p\). For every algorithm satisfying \(\EE N\le n\), we have
		\begin{align}
			\EE|X_1-U|&\ge\frac d4\Bigl(pc_0-\frac{n}{M+1}\Bigr),\label{eq:local-cost}\\
			\PP\bigl(|X_1-U|\ge d/4\bigr)&\ge\frac12\left(pc_0-\frac{n}{M+1}\right).\label{eq:local-prob}
		\end{align}
	\end{lemma}

	\begin{proof}
		Let \(\xi\), \(W^1\) and \(W^2\) be as in Proposition~\ref{prop:local},
		and let \(U^1\) and \(U^2\) denote the outputs of the algorithm applied
		to \((\xi,W^1)\) and \((\xi,W^2)\), respectively. By property~(i) of
		Proposition~\ref{prop:local}, we have
		\begin{equation}\label{eq:joint-law}
			\cL(X_1^1,N^1,U^1)=\cL(X_1^2,N^2,U^2)=\cL(X_1,N,U).
		\end{equation}
		Put
		\[
		\cA=\{N^1\le M\}\cap\{|X_1^1-X_1^2|\ge d/2\}.
		\]
		First, we show that
		\[
		\PP(\cA)\ge pc_0-\frac{n}{M+1}.
		\]
		By \eqref{eq:joint-law}, we have \(\EE N^1=\EE N\le n\), and Markov's
		inequality yields
		\[
		\PP(N^1>M)=\PP(N^1\ge M+1)\le\frac{n}{M+1}.
		\]
		Note that the event \(\{X^1_{\sigma^1}=r\}\) is determined by
		\(\cP^1\), and that \(\PP(X^1_{\sigma^1}=r)=\PP(X_\sigma=r)\ge p\) by
		property~(i). Taking expectations in \eqref{eq:local-separation} on
		this event, we obtain
		\[
		\PP\bigl(|X_1^1-X_1^2|\ge d/2\bigr)
		\ge c_0\PP(X^1_{\sigma^1}=r)\ge pc_0.
		\]
		Combining the latter two estimates yields the lower bound for
		\(\PP(\cA)\).

		Next, we prove \eqref{eq:local-cost}. By property~(ii), we have
		\(N^1=N^2\le M\) and \(D^1_{N^1}=D^2_{N^2}\) on \(\{N^1\le M\}\). As
		both runs use the same seed \(\xi\), we obtain
		\[
		U^1=U_{N^1}(\xi,D^1_{N^1})=U_{N^2}(\xi,D^2_{N^2})=U^2
		\qquad\text{on }\{N^1\le M\}.
		\]
		In particular, \(|X_1^1-X_1^2|\le|X_1^1-U^1|+|X_1^2-U^2|\) on \(\cA\).
		Using \eqref{eq:joint-law}, we obtain
		\begin{align*}
			2\EE|X_1-U|
			&=\EE\bigl[|X_1^1-U^1|+|X_1^2-U^2|\bigr]
			\ge\EE\bigl[\mathbf 1_{\cA}|X_1^1-X_1^2|\bigr]\\
			&\ge\frac d2\PP(\cA)
			\ge\frac d2\Bigl(pc_0-\frac{n}{M+1}\Bigr),
		\end{align*}
		which proves \eqref{eq:local-cost}.

		It remains to prove \eqref{eq:local-prob}. On \(\cA\), at least one of
		the errors \(|X_1^1-U^1|\) and \(|X_1^2-U^2|\) is at least \(d/4\).
		Using \eqref{eq:joint-law} once more, we obtain
		\begin{align*}
			2\PP\bigl(|X_1-U|\ge d/4\bigr)
			&=\PP\bigl(|X_1^1-U^1|\ge d/4\bigr)
			+\PP\bigl(|X_1^2-U^2|\ge d/4\bigr)\\
			&\ge\PP(\cA)
			\ge pc_0-\frac{n}{M+1}.
		\end{align*}
	\end{proof}

	We now choose the parameters \(L_j\) according to the prescribed
	sequence \(\{\varepsilon_n\}_{n\ge1}\). The aim is to construct
	a single pair of coefficients \(a,b\), independent of \(n\),
	for which the required lower error bound holds for every \(n\ge1\).

	\begin{proof}[\textbf{Proof of Theorem~\ref{thm:main}}]
		Fix a sequence of positive real numbers \(\{\varepsilon_n\}_{n\ge1}\) with \(\varepsilon_n\to0\). Let \(\Lambda_j\) and \(p_j\) be as in Proposition~\ref{prop:arrival}, and let \(c_0\) be the constant in Proposition~\ref{prop:local}.

		\medskip\noindent\emph{Step 1: A lower error bound for fixed \(j\).}
		Fix \(j\ge1\) and a positive integer \(n_j\), and choose
		\begin{equation}\label{eq:caps}
			M_j=\Bigl\lceil\frac{2n_j}{p_jc_0}\Bigr\rceil,\qquad
			L_j\ge\max\{\Lambda_j,L_0(d_j,M_j)\},\qquad
			h_j=e^{-2L_j}\le2^{-j}.
		\end{equation}
		Let the remaining parameters satisfy \(L_i\ge\Lambda_i\), \(i\ne j\).
		As \(L_j\ge\Lambda_j\) as well, Proposition~\ref{prop:arrival} gives
		\[
		\PP\bigl(X_t=r_j\text{ for some }t\in[0,1/4]\bigr)\ge p_j,
		\]
		and as \(L_j\ge L_0(d_j,M_j)\), Proposition~\ref{prop:local} applies
		with \(r=r_j\), \(d=d_j\) and \(M=M_j\). For every algorithm satisfying
		\(\EE N\le n\le n_j\), we have \(n/(M_j+1)\le p_jc_0/2\), so that
		Lemma~\ref{lem:sep-to-error} with \(p=p_j\) gives
		\begin{equation}\label{eq:per-well}
			\EE|X_1-U|
			\ge\frac{d_j}{4}\Bigl(p_jc_0-\frac{n}{M_j+1}\Bigr)
			\ge\frac{p_jc_0d_j}{8},
		\end{equation}
		where the lower bound \(p_jc_0d_j/8\) is independent of \(n_j\) and of
		all the parameters \(L_i\), whereas \(n_j\) can be any positive
		integer, since \eqref{eq:caps} only requires \(L_j\) to be sufficiently
		large.

		\medskip\noindent\emph{Step 2: Choice of the sequence \(\{n_j\}_{j\ge1}\).}
		The lower bound obtained in Step~1 for \(j=1\) may be smaller than some terms of the sequence \(\{\varepsilon_n\}_{n\ge1}\). To deal with this, we will multiply the solution by a constant \(\Gamma\ge1\) in Step~3. Choose \(\Gamma\) such that
		\begin{equation}\label{eq:scaling-choice}
			\frac{\Gamma p_1c_0d_1}{8}\ge\sup_{n\ge1}\varepsilon_n.
		\end{equation}
		Since \(\varepsilon_n\to0\) as \(n\to\infty\), we can choose a
		strictly increasing sequence of positive integers \(\{n_j\}_{j\ge1}\)
		such that
		\[
		\varepsilon_n\le\frac{\Gamma p_{j+1}c_0d_{j+1}}{8}
		\qquad\text{for every }n>n_j.
		\]
		Setting \(n_0=0\) and combining the above inequality with \eqref{eq:scaling-choice}, we obtain
		\begin{equation}\label{eq:target-tails}
			\varepsilon_n\le\frac{\Gamma p_jc_0d_j}{8},
			\qquad n_{j-1}<n\le n_j,\quad j\ge1.
		\end{equation}

		\medskip\noindent\emph{Step 3: Choice of the coefficients and spatial scaling.}
		With the sequence \(\{n_j\}_{j\ge1}\) fixed, we choose \(M_j,L_j\) and \(h_j\) according to \eqref{eq:caps} for every \(j\ge1\). This determines the coefficients \(a,b\) defined in Section~\ref{sec:coefficients}. By \eqref{eq:coef-bounds}, both coefficients are smooth and bounded, and \(b\) is strictly positive with bounded derivatives of every positive order. The condition \(0<b(r_j)=\sqrt{h_j}\le2^{-j/2}\) gives \(\inf_{\R}b=0\).

		We now set
		\[
		X_t^{(\Gamma)}=\Gamma X_t,\qquad
		a^{(\Gamma)}(x)=\Gamma a(x/\Gamma),\qquad
		b^{(\Gamma)}(x)=\Gamma b(x/\Gamma),
		\]
		then \(X^{(\Gamma)}\) solves \eqref{eq:sde} with coefficients \(a^{(\Gamma)},b^{(\Gamma)}\), which are again smooth and bounded, with \(b^{(\Gamma)}>0\) and \(\inf_{\R}b^{(\Gamma)}=0\). For every integer \(k\ge1\), the relation
		\[
		(b^{(\Gamma)})^{(k)}(x)=\Gamma^{1-k}b^{(k)}(x/\Gamma)
		\]
		implies that \(\|(b^{(\Gamma)})^{(k)}\|_\infty<\infty\); in particular, \(b^{(\Gamma)}\) is globally Lipschitz continuous.

		Multiplying the output by \(\Gamma\) gives a one-to-one correspondence
		between the algorithms for the two equations, and this correspondence
		does not change the number of evaluations. We thus obtain
		\[
		e_n^{\rm av}(a^{(\Gamma)},b^{(\Gamma)})
		=\Gamma e_n^{\rm av}(a,b).
		\]
		For any \(n\ge1\), choose \(j\) such that \(n_{j-1}<n\le n_j\). Combining \eqref{eq:per-well} and \eqref{eq:target-tails}, we obtain
		\[
		e_n^{\rm av}(a^{(\Gamma)},b^{(\Gamma)})
		=\Gamma e_n^{\rm av}(a,b)
		\ge\frac{\Gamma p_jc_0d_j}{8}
		\ge\varepsilon_n.
		\]
		The coefficients \(a^{(\Gamma)},b^{(\Gamma)}\) are independent of
		\(n\) and are thus the desired ones, which completes the proof.
	\end{proof}

	\begin{proof}[\textbf{Proof of Corollary~\ref{cor:tail}}]
		We follow the proof of Theorem~\ref{thm:main} with the same
		constant \(\Gamma\). Let \(\{n_j\}_{j\ge1}\) be the sequence
		chosen in Step~2 of that proof; we can choose a strictly
		increasing sequence of positive integers \(\{\widetilde n_j\}_{j\ge1}\)
		such that
		\[
		s_n\le\frac{d_{j+1}}{4},\qquad
		v_n\le\frac{p_{j+1}c_0}{4}
		\qquad\text{for every }n>\widetilde n_j.
		\]
		We replace \(n_j\) by \(\max\{n_j,\widetilde n_j\}\) and keep
		the notation \(n_j\) for the resulting sequence.
		With the new sequence \(\{n_j\}_{j\ge1}\), we choose \(M_j,L_j\)
		and \(h_j\) according to \eqref{eq:caps} and construct the
		coefficients \(a,b\) as in Section~\ref{sec:coefficients}.
		We then define
		\[
		a^{(\Gamma)}(x)=\Gamma a(x/\Gamma),\qquad
		b^{(\Gamma)}(x)=\Gamma b(x/\Gamma),
		\]
		and the corresponding solution is \(X^{(\Gamma)}=\Gamma X\). By the proof of Theorem~\ref{thm:main}, these coefficients still
		satisfy its conclusion.

		For \(n>n_1\), let \(j\) be such that \(n_{j-1}<n\le n_j\).
		For every algorithm satisfying \(\EE N\le n\),
		\eqref{eq:local-prob} and the choice of \(M_j\) give
		\[
		\PP\bigl(|X_1-U|\ge d_j/4\bigr)\ge\frac{p_jc_0}{4}.
		\]
		Using \(X^{(\Gamma)}=\Gamma X\), \(U^{(\Gamma)}=\Gamma U\),
		\(\Gamma\ge1\) and \(s_n\le d_j/4\), we obtain
		\begin{align*}
			\PP\bigl(|X_1^{(\Gamma)}-U^{(\Gamma)}|\ge s_n\bigr)
			&=\PP\bigl(|X_1-U|\ge s_n/\Gamma\bigr)\\
			&\ge\PP\bigl(|X_1-U|\ge d_j/4\bigr)
			\ge\frac{p_jc_0}{4}
			\ge v_n,
		\end{align*}
		which gives the desired result upon taking the infimum over
		all algorithms satisfying \(\EE N\le n\).
	\end{proof}

	\section{Exit times from a narrow well}\label{sec:clocks}

	In this section, we establish the exponential exit law for the
	microscopic equations introduced in Section~\ref{sec:profiles}.
	For the comparison arguments in Section~\ref{sec:coupling},
	we need estimates that are uniform in the initial position
	and in small constant perturbations of the drift.
	\subsection{The exponential exit law}

	We denote by \(\PP_x^f\) the law on \(C([0,\infty),\R)\) of the
	solution to \eqref{eq:micro}, and by \(\EE_x^f\) the corresponding
	expectation. Here the equation is considered for all \(s\ge0\), with
	initial condition \(Z_0=x\in\R\), a bounded, globally Lipschitz drift
	\(f\), and a standard Brownian driver \(B\). On this path space we write
	\[
	H_y=\inf\{s\ge0:Z_s=y\},\qquad H_{y,y'}=H_y\wedge H_{y'},
	\qquad \cL_f=\tfrac12\partial_{zz}+f\partial_z ,
	\]
	with \(\inf\varnothing=\infty\). The confining drift \(m\) and releasing drift \(g_L\) agree up to \(L\), the left endpoint of the barrier.
	For the confining dynamics, we consider the first hit of \(L\);
	for the releasing dynamics, we consider the first hit of \(2L\),
	which lies beyond the barrier.

	\begin{proposition}\label{prop:clocks}
		There exist constants \(\lc,\lr>0\) depending only on
		\(m\) and \(\rho\). For any \(\delta_L\ge0\) and \(\mu_L>0\) such
		that \(\delta_L\to0\), \(\mu_L\to\infty\), and \(\mu_L/L\to0\) as
		\(L\to\infty\), the following limits hold:
		\begin{equation}\label{eq:clock-limit}
			\begin{aligned}
				&\sup_{|\theta|\le\delta_L/L}\ \sup_{|x|\le\mu_L}\ \sup_{0\le t\le1}
				\big|\PP_x^{m+\theta}(hH_L\le t)-(1-e^{-\lc t})\big|\to0,\\
				&\sup_{|\theta|\le\delta_L/L}\ \sup_{|x|\le\mu_L}\ \sup_{0\le t\le1}
				\big|\PP_x^{g_L+\theta}(hH_{2L}\le t)-(1-e^{-\lr t})\big|\to0.
			\end{aligned}
		\end{equation}
		Moreover, the unperturbed confining dynamics satisfy
		\begin{equation}\label{eq:clock-confinement}
			\lim_{L\to\infty}\sup_{s\ge0}\PP_0^m(|Z_s|>\mu_L)=0,\qquad
			\PP_0^m(H_{-2L}\le h^{-1})=O(e^{-L}).
		\end{equation}
	\end{proposition}

	Unless stated otherwise, the estimates below are uniform over \(|\theta|\le\delta_L/L\), and \(L\) is so large that
	\begin{equation}\label{eq:tilt-small}
		|\theta|\le\tfrac14,\qquad 2|\theta|(L+\tfrac12)\le\tfrac12.
	\end{equation}
	The two limits in \eqref{eq:clock-limit} are proved by the same argument, and in the proof we write \((f,R)=(m+\theta,L)\) or \((f,R)=(g_L+\theta,2L)\). Starting at zero, let
	\[
	\tau_1=H_{-1,1},\qquad
	\zeta=\inf\{s\ge\tau_1:Z_s\in\{0,R\}\},\qquad
	I=\mathbf1_{\{Z_\zeta=R\}} .
	\]
	We call the path up to \(\zeta\) a \emph{cycle} and denote by \(p_{L,\theta}=\PP_0^f(I=1)\) the probability of a successful cycle. An unsuccessful cycle returns to zero, so by the strong Markov property a new independent cycle starts.
	Before proving Proposition~\ref{prop:clocks}, we establish the cycle estimates for \eqref{eq:clock-limit} in the next two subsections.

	\subsection{Cycle success probability \texorpdfstring{\(p_{L,\theta}\)}{p(L, theta)}}
	To compute the probability that one cycle reaches its target, we use \(F(z)=\int_0^z m(v)\,dv\) and the scale function of the microscopic equation
	\[
	S_f(x)=\int_0^x\exp\Bigl(-2\int_0^y f(v)\,dv\Bigr)dy ,
	\]
	with \(\cL_f S_f=0\).
	\begin{lemma}\label{lem:cycle-success}
		For either choice \((f,R)=(m+\theta,L)\) or \((f,R)=(g_L+\theta,2L)\), we have
		\begin{equation}\label{eq:clock-success-limit}
			\sup_{|\theta|\le\delta_L/L}\Bigl|\frac{p_{L,\theta}}{h}-c\Bigr|
			\longrightarrow0,\qquad c=\frac{S_m(1)}{2S_*},
		\end{equation}
		where
		\[
		S_*=e^{-2F(1)-2}\times
		\begin{cases}
			1/2, & R=L,\\[2pt]
			\displaystyle\int_{-\infty}^{\infty}e^{2y-4\Upsilon(y)}\,dy,
			& R=2L,
		\end{cases}
		\qquad \Upsilon(y)=\int_0^y\rho(v)\,dv .
		\]
		In both cases \(0<S_*<\infty\) and \(c>0\). We write \(c_{\mathrm c}\) and
		\(c_{\mathrm r}\) for the two values of \(c\).
	\end{lemma}

	\begin{proof}
		We first derive the exit probabilities.
		Let \(y_-<y_+\), let \(x\in[y_-,y_+]\) be the initial position and put \(\tau=H_{y_-}\wedge H_{y_+}\). Since the drift is bounded, a sufficiently large Brownian increment forces an exit from \([y_-,y_+]\) within a unit time interval. The independence of successive increments ensures that \(\tau<\infty\) almost surely.

		By It\^o's formula and \(\cL_f S_f=0\), we obtain
		\[
		\begin{aligned}
			S_f(Z_{t\wedge\tau})
			&=S_f(x)+\int_0^{t\wedge\tau}\cL_f S_f(Z_s)\,ds
			+\int_0^{t\wedge\tau}S_f'(Z_s)\,dB_s\\
			&=S_f(x)+\int_0^{t\wedge\tau}S_f'(Z_s)\,dB_s.
		\end{aligned}
		\]
		The stochastic integral has mean zero because \(S_f'\) is bounded on \([y_-,y_+]\). Since \(S_f\) is bounded on this interval and \(\tau<\infty\) almost surely, dominated convergence gives
		\[
		\begin{aligned}
			S_f(x)=\EE_x^f[S_f(Z_\tau)]=S_f(y_-)\PP_x^f(H_{y_-}<H_{y_+})+S_f(y_+)\PP_x^f(H_{y_+}<H_{y_-}).
		\end{aligned}
		\]
		Solving for \(\PP_x^f(H_{y_+}<H_{y_-})\) yields
		\begin{equation}\label{eq:scale-exit}
			\PP_x^f(H_{y_+}<H_{y_-})
			=\frac{S_f(x)-S_f(y_-)}{S_f(y_+)-S_f(y_-)},\qquad y_-\le x\le y_+ .
		\end{equation}

		Next, we estimate the probability of a successful cycle starting at 0.
		A successful cycle leaves \((-1,1)\) at \(1\), then hits \(R\)
		before returning to \(0\). Applying \eqref{eq:scale-exit} with \(S_f(0)=0\) gives
		\begin{equation}\label{eq:clock-success}
			p_{L,\theta}=
			\frac{-S_f(-1)}{S_f(1)-S_f(-1)}\cdot\frac{S_f(1)}{S_f(R)} .
		\end{equation}
		On \([-1,1]\) both drifts equal \(m+\theta\), so \(S_f\to S_m\) uniformly on
		\([-1,1]\) as \(\theta\to0\). As \(F\) is even, \(S_m\) is odd, and the
		first factor in \eqref{eq:clock-success} tends to \(1/2\).

		Finally, we estimate \(S_f(R)\) for the two choices of \(R\).
		Writing \(x=L+y\ge1\), we have \(F(x)=F(1)-(x-1)\) and
		\[
		\int_0^x f(v)\,dv=F(x)+\theta x+2\Upsilon_f(y),
		\qquad
		\Upsilon_f(y)=
		\begin{cases}
			0, & f=m+\theta,\\
			\Upsilon(y), & f=g_L+\theta.
		\end{cases}
		\]
		Consequently,
		\begin{equation}\label{eq:scale-density}
			h\,S_f'(L+y)=e^{-2F(1)-2}\,e^{2y-4\Upsilon_f(y)}\,e^{-2\theta(L+y)} .
		\end{equation}
		By \eqref{eq:scale-density} and a change
		of variables, we get
		\[
		\begin{aligned}
			hS_f(R)=hS_f(1)+e^{-2F(1)-2}\int_{1-L}^{R-L}
			e^{2y-4\Upsilon_f(y)}e^{-2\theta(L+y)}\,dy .
		\end{aligned}
		\]
		Since \(1\le L+y\le R\le2L\) and \(|\theta|\le\delta_L/L\), we have
		\(
		\bigl|e^{-2\theta(L+y)}-1\bigr|\le \varepsilon_L,
		\)
		where \(\varepsilon_L=e^{4\delta_L}-1\to0\), and
		\[
		hS_f(R)=hS_f(1)+e^{-2F(1)-2}\bigl(1+O(\varepsilon_L)\bigr)
		\int_{1-L}^{R-L}e^{2y-4\Upsilon_f(y)}\,dy.
		\]

		\emph{Case \(R=L\).} We have \(\Upsilon_f=0\), and
		\(\int_{1-L}^{0}e^{2y}\,dy\to\frac12\).

		\emph{Case \(R=2L\).} Since \(e^{2y-4\Upsilon(y)}\) is nonnegative and integrable, the integral over \([1-L, R-L]\) increases to the integral over \(\R\).
		In both cases, \(hS_f(R)\to S_*\) uniformly in \(\theta\).
		Substituting this limit into \eqref{eq:clock-success} yields
		\eqref{eq:clock-success-limit}.
	\end{proof}

	\subsection{Cycle duration \texorpdfstring{\(\zeta\)}{zeta}}

	To estimate the cycle duration, we compare it with the time
	\(\zeta_\infty^\theta\) for the process with drift \(m+\theta\)
	to leave \((-1,1)\) from \(0\) and then return to \(0\).

	\begin{lemma}\label{lem:cycle-time}
		\leavevmode
		\begin{enumerate}
			\item[(i)] For \(|\theta|\le1/4\) and \(x\in\R\),
			\(\EE_x^{m+\theta}H_0\le C(1+|x|)\) and \(\EE_x^{m+\theta}H_0^2\le C(1+x^2)\).
			\item[(ii)] Under \eqref{eq:tilt-small}, for \(z\in[0,2L]\) and \(x\in[0,L]\),
			\[
			\EE_z^{g_L+\theta}H_{0,2L}\le2(L+\tfrac12)^2,\qquad
			\EE_z^{g_L+\theta}H_{0,2L}^2\le8(L+\tfrac12)^4,
			\]
			and \(\EE_x^{m+\theta}H_{0,L}\le2L^2\).
			\item[(iii)] For either choice of \((f,R)\),
			\(\EE_0^f\zeta\to\bar\zeta:=\EE_0^m\zeta_\infty^0\in(0,\infty)\) and \(\EE_0^f\zeta^2=O(1)\).
		\end{enumerate}
	\end{lemma}

	\begin{proof}
		\emph{Proof of (i).} For \(y\ge0\), define \(u_1(0)=u_2(0)=0\) and
		\begin{align*}
			u_1'(y)&=2\int_y^\infty \exp\Bigl(2\int_y^z(m(v)+\theta)\,dv\Bigr)dz,\\
			u_2'(y)&=4\int_y^\infty \exp\Bigl(2\int_y^z(m(v)+\theta)\,dv\Bigr)u_1(z)\,dz,
		\end{align*}
		with \(\cL_{m+\theta}u_1=-1\) and \(\cL_{m+\theta}u_2=-2u_1\).
		For \(y\ge1\), the exponential factor is at most \(e^{-3(z-y)/2}\) because \(m=-1\) on \([1,\infty)\).
		For \(0\le y\le1\), it is at most \(e^{5/2}\) for \(z\le1\) and at most \(e^{5/2}e^{-3(z-1)/2}\) for \(z\ge1\). Hence \(0\le u_1'\le C\) and \(0\le u_2'(y)\le C(1+y)\), so that \(u_1(y)\le C(1+y)\) and \(u_2(y)\le C(1+y^2)\).

		For \(0<x<A\), It\^o's formula at \(\tau=t\wedge H_0\wedge H_A\) and \(u_1,u_2\ge0\) yield
		\[
		\EE_x^{m+\theta}\tau\le u_1(x),\qquad
		\EE_x^{m+\theta}\int_0^\tau2u_1(Z_s)\,ds\le u_2(x).
		\]
		We let \(A\to\infty\) and then \(t\to\infty\). By nonexplosion and
		monotone convergence, both bounds hold with \(H_0\) in place of \(\tau\).
		For the second moment, Tonelli's theorem and the Markov property give
		\begin{align*}
		\EE_x^{m+\theta}H_0^2
		&=2\int_0^\infty\EE_x^{m+\theta}\bigl[\mathbf 1_{\{s<H_0\}}
		\EE_{Z_s}^{m+\theta}H_0\bigr]\,ds\\
		&\le\EE_x^{m+\theta}\int_0^{H_0}2u_1(Z_s)\,ds\le u_2(x).
		\end{align*}
		The case \(x<0\) follows by reflection, which changes \(m+\theta\) into \(m-\theta\), and the case \(x=0\) is immediate.

		\medskip\noindent\emph{Proof of (ii).} We take \(Q(z)=(z-L-1/2)^2\) and use the sign of \(g_L\) together
		with \eqref{eq:tilt-small} to obtain, for \(z\in[0,2L]\),
		\[
		\cL_{g_L+\theta}Q(z)=1+2(z-L-\tfrac12)(g_L(z)+\theta)
		\ge1-2|\theta|(L+\tfrac12)\ge\tfrac12.
		\]
		Applying It\^o's formula at \(\tau=t\wedge H_{0,2L}\) gives
		\(\EE_z^{g_L+\theta}\tau
		\le2\bigl(\EE_z^{g_L+\theta}Q(Z_\tau)-Q(z)\bigr)
		\le2(L+\tfrac12)^2\). We then let \(t\to\infty\).
		The residual-time identity used in the proof of~(i) yields
		\begin{align*}
			\EE_z^{g_L+\theta}H_{0,2L}^2
			&=2\EE_z^{g_L+\theta}\int_0^{H_{0,2L}}
			\EE_{Z_s}^{g_L+\theta}H_{0,2L}\,ds\\
			&\le2\Bigl(\sup_{y\in[0,2L]}\EE_y^{g_L+\theta}H_{0,2L}\Bigr)^2
			\le8(L+\tfrac12)^4.
		\end{align*}
		For the third bound, we take \(Q(z)=(z-L)^2\). On \([0,L]\), \((z-L)m(z)\ge0\) yields \(\cL_{m+\theta}Q\ge1-2L|\theta|\ge1/2\), and the same argument gives \(\EE_x^{m+\theta}H_{0,L}\le2L^2\).

		\medskip\noindent\emph{Proof of (iii).} We first bound the second moment of \(\zeta_\infty^\theta\).
		Write
		\[
		\zeta_\infty^\theta=\tau_1+T_{\mathrm{ret}},\qquad
		T_{\mathrm{ret}}=\inf\{s\ge0:Z_{\tau_1+s}=0\}.
		\]
		On \(\{\tau_1>k+1\}\), both \(Z_k\) and \(Z_{k+1}\) lie in \((-1,1)\).
		Since \(\|m+\theta\|_\infty\le5/4\), it follows that
		\[
		B_{k+1}-B_k
		=Z_{k+1}-Z_k-\int_k^{k+1}(m(Z_s)+\theta)\,ds
		\le 2+\frac54=\frac{13}{4}.
		\]
		By independence of the Brownian increment from the history up to time \(k\), we have \(\PP_0^{m+\theta}(\tau_1>k)\le (1-\PP(B_1>13/4))^k\), and
		\[
		\EE_0^{m+\theta}\tau_1^2
		=2\int_0^\infty t\,\PP_0^{m+\theta}(\tau_1>t)\,dt
		\le \sum_{k=0}^\infty (2k+1)(1-\PP(B_1>13/4))^k<\infty.
		\]
		At time \(\tau_1\), the process is at either \(-1\) or \(1\).
		By the strong Markov property and part~(i),
		\begin{equation}\label{eq:Strongmarkov_a}
			\EE_0^{m+\theta}\!\left[T_{\mathrm{ret}}^2\mid\cF_{\tau_1}\right]
			=\EE_{Z_{\tau_1}}^{m+\theta}H_0^2
			\le C,
		\end{equation}
		where \(C\) is independent of \(\theta\). Combining the two bounds gives
		\begin{equation}\label{eq:zeta_infty^2_bound}
			\sup_{|\theta|\le1/4}\EE_0^{m+\theta}(\zeta_\infty^\theta)^2
			\le 2\sum_{k=0}^\infty (2k+1)(1-\PP(B_1>13/4))^k+2C<\infty.
		\end{equation}

		We next show that \(\EE_0^{m+\theta}\zeta_\infty^\theta\) is continuous at \(\theta=0\).
		By Girsanov's formula and the Cauchy--Schwarz inequality, the path laws
		under \(m+\theta\) converge in total variation to those under \(m\) on
		every finite time interval as \(\theta\to0\). Using the moment bound \eqref{eq:zeta_infty^2_bound}, we get
		\begin{equation}\label{eq:clock-return-mean}
			\EE_0^{m+\theta}\zeta_\infty^\theta
			\longrightarrow \EE_0^m\zeta_\infty^0=\bar\zeta.
		\end{equation}
		The exit time from \((-1,1)\) is strictly positive, so \(\bar\zeta>0\).

		To compare \(\zeta\) with \(\zeta_\infty^\theta\),
		we drive the processes with drifts \(f\) and \(m+\theta\) by the same
		Brownian motion, and denote the latter process by \(\widehat Z\).
		The two paths agree up to
		\[
		\tau_*:=\inf\{s\ge\tau_1:\widehat Z_s\in\{0,L\}\},
		\qquad A_L:=\{\widehat Z_{\tau_*}=L\}.
		\]
		The case \(R=L\) of Lemma~\ref{lem:cycle-success} gives
		\(\PP(A_L)=O(h)\). Put \(U=\zeta_\infty^\theta-\tau_*\) and \(\widetilde U=\zeta-\tau_*\).
		On \(A_L^c\), both processes are at zero at time \(\tau_*\), so that
		\(U=\widetilde U=0\).
		As in \eqref{eq:Strongmarkov_a}, we have
		\(\EE[U\mid\cF_{\tau_*}]=\mathbf1_{A_L}\EE_L^{m+\theta}H_0
		\le C(1+L)\mathbf1_{A_L}\).
		For \(j=1,2\), part~(ii) gives
		\[
		\EE[\widetilde U^j\mid\cF_{\tau_*}]
		=
		\begin{cases}
			0, & R=L,\\
			\mathbf1_{A_L}\EE_L^{g_L+\theta}H_{0,2L}^j, & R=2L
		\end{cases}
		\le CL^{2j}\mathbf1_{A_L}.
		\]
		Using the above moment bounds, \(\PP(A_L)=O(h)\) and \(\tau_*\le\zeta_\infty^\theta\), we obtain
		\[
		\begin{aligned}
			&\bigl|\EE_0^f\zeta-\EE_0^{m+\theta}\zeta_\infty^\theta\bigr|
			\le \EE U+\EE\widetilde U\le Ch(1+L+L^2),\\
			&\EE_0^f\zeta^2
			\le 2\EE_0^{m+\theta}(\zeta_\infty^\theta)^2+2\EE\widetilde U^2
			\le 2\EE_0^{m+\theta}(\zeta_\infty^\theta)^2+ChL^4.
		\end{aligned}
		\]
		As \(L\to\infty\), we have \(\theta\to0\), and both error terms
		vanish since \(h=e^{-2L}\). Combining these estimates with \eqref{eq:zeta_infty^2_bound} and \eqref{eq:clock-return-mean} proves~(iii).
	\end{proof}

	\subsection{Proof of Proposition~\ref{prop:clocks}}
	We now prove Proposition~\ref{prop:clocks}. With \(c\) and
	\(\bar\zeta\) as in Lemmas~\ref{lem:cycle-success}
	and~\ref{lem:cycle-time}, respectively, set \(\lambda=c/\bar\zeta\) and write \(\lambda=\lc\) when \((f,R)=(m+\theta,L)\) and
	\(\lambda=\lr\) when \((f,R)=(g_L+\theta,2L)\).
	\begin{proof}[\textbf{Proof of Proposition~\ref{prop:clocks}}]
		To prove \eqref{eq:clock-limit}, we begin with the Laplace transform
		of \(hH_R\) for the process started at zero.
		Conditioning on the first cycle, we obtain for \(q>0\),
		\[
		\EE_0^fe^{-qhH_R}
		=\EE_0^f[e^{-qh\zeta}I]+\EE_0^f[e^{-qh\zeta}(1-I)]\,\EE_0^fe^{-qhH_R},
		\]
		and hence
		\begin{equation}\label{eq:4_4_1}
			\EE_0^fe^{-qhH_R}
			=\frac{\EE_0^f[e^{-qh\zeta}I]}{1-\EE_0^f[e^{-qh\zeta}(1-I)]}.
		\end{equation}
		By the Cauchy--Schwarz inequality and Lemmas~\ref{lem:cycle-success}
		and~\ref{lem:cycle-time},
		\(\EE_0^f[\zeta I]\le(\EE_0^f\zeta^2)^{1/2}p_{L,\theta}^{1/2}=O(h^{1/2})\). Using
		\(0\le1-e^{-v}\le v\) and \(0\le e^{-v}-1+v\le v^2/2\) for \(v\ge0\), we
		obtain
		\begin{align}
			& \EE_0^f[e^{-qh\zeta}I]=p_{L,\theta}+O(h^{3/2}),\label{eq:4_4_2}\\
			& 1-\EE_0^f[e^{-qh\zeta}(1-I)]
			=p_{L,\theta}+qh\EE_0^f[\zeta(1-I)]+O(h^2\EE_0^f\zeta^2)\notag\\
			&\hphantom{1-\EE_0^f[e^{-qh\zeta}(1-I)]}=p_{L,\theta}+qh\bar\zeta+o(h).\label{eq:4_4_3}
		\end{align}
		Substituting \eqref{eq:4_4_2} and \eqref{eq:4_4_3} into \eqref{eq:4_4_1} gives
		\begin{equation}\label{eq:laplace_trans_}
			\EE_0^f e^{-qhH_R}\longrightarrow\frac{c}{c+q\bar\zeta}=\frac{\lambda}{\lambda+q}.
		\end{equation}

		We next use \eqref{eq:laplace_trans_} to obtain convergence of the
		distribution functions for the process started at zero.
		Let
		\(E\sim\operatorname{Exp}(\lambda)\) and set
		\(Y_R=e^{-hH_R}\) and \(Y=e^{-E}\). Taking \(q=k\) in
		\eqref{eq:laplace_trans_} gives, for each integer \(k\ge1\),
		\[
		\EE_0^f Y_R^k
		=\EE_0^f e^{-khH_R}
		\longrightarrow \frac{\lambda}{\lambda+k}
		=\EE Y^k,
		\]
		which shows the expectations of \(Y_R^k\) converge uniformly to those of \(Y^k\).
		For \(\phi\in C([0,1])\), the Weierstrass approximation theorem gives
		\[
		\bigl|\EE_0^f\phi(Y_R)-\EE\phi(Y)\bigr|\rightarrow0,
		\]
		which shows that the law of \(Y_R\) converges weakly to that of \(Y\).
		For each \(t\in[0,1]\), we have
		\[
		\PP_0^f(hH_R\le t)
		=\PP_0^f(Y_R\ge e^{-t})
		\xrightarrow[L\to\infty]{}
		\PP(Y\ge e^{-t})
		=1-e^{-\lambda t}.
		\]
		For each fixed \(t\), the convergence is uniform over the admissible \(\theta\), and monotonicity of the distribution functions and continuity of the limit give uniformity in \(t\in[0,1]\) as well.

		We now extend the convergence at \(x=0\) to all initial positions
		\(|x|\le\mu_L\). If \(x<0\), then \(H_{0,R}=H_0\), and the drift on
		the negative half-line is \(m+\theta\). Thus,
		Lemma~\ref{lem:cycle-time}(i) gives
		\(\EE_x^f H_{0,R}\le C(1+\mu_L)\). If \(0\le x\le\mu_L\), we instead
		use Lemma~\ref{lem:cycle-time}(ii) to obtain
		\(\EE_x^f H_{0,R}=O(L^2)\). On \([1,\mu_L]\), we have
		\(f=-1+\theta\). Using this in \eqref{eq:scale-exit},
		together with the positive limits of \(hS_f(R)\) established in the
		proof of Lemma~\ref{lem:cycle-success}, we obtain
		\begin{equation}\label{eq:P_H_R_H_0}
			\PP_x^f(H_R<H_0)=\frac{S_f(x)}{S_f(R)}
			\le Ch\bigl(1+e^{2\mu_L+2|\theta|\mu_L}\bigr)\longrightarrow0
			\qquad(0\le x\le\mu_L).
		\end{equation}
		Now fix \(\varepsilon>0\). Combining Markov's inequality with
		\eqref{eq:P_H_R_H_0} gives
		\begin{equation}\label{eq:4_4_o1}
			\sup_{|\theta|\le\delta_L/L}\ \sup_{|x|\le\mu_L}
			\Bigl(\PP_x^f(hH_{0,R}>\varepsilon)+\PP_x^f(H_R<H_0)\Bigr)
			\to0,
		\end{equation}
		where the second probability is zero when \(x<0\).

		Define \(G_\varepsilon=\{hH_{0,R}\le\varepsilon,\ H_0<H_R\}\) and
		decompose the probability as
		\[
		\PP_x^f(hH_R\le t)
		=\PP_x^f(hH_R\le t,\,G_\varepsilon^c)
		+\PP_x^f(hH_R\le t,\,G_\varepsilon).
		\]
		The first term is controlled by \eqref{eq:4_4_o1}:
		\begin{equation}\label{eq:4_4_Gc}
			0\le\PP_x^f(hH_R\le t,\,G_\varepsilon^c)
			\le\PP_x^f(G_\varepsilon^c),
		\end{equation}
		and the right-hand side tends to zero uniformly in \(x\) and \(\theta\).
		To handle the second term, we use \(H_{0,R}=H_0\) on
		\(G_\varepsilon\) and apply the strong Markov property at \(H_{0,R}\):
		\[
		\PP_x^f(hH_R\le t,\,G_\varepsilon)
		=\EE_x^f\!\left[
		\mathbf1_{G_\varepsilon}
		\left.\PP_0^f(hH_R\le t-s)\right|_{s=hH_{0,R}}
		\right].
		\]
		On \(G_\varepsilon\), we have \(0\le hH_{0,R}\le\varepsilon\).
		Thus, by monotonicity of the distribution function,
		\begin{equation}\label{eq:4_4_G}
			\PP_0^f(hH_R\le t-\varepsilon)\,\PP_x^f(G_\varepsilon)
			\le \PP_x^f(hH_R\le t,\,G_\varepsilon)
			\le \PP_0^f(hH_R\le t)\,\PP_x^f(G_\varepsilon).
		\end{equation}
		Together, \eqref{eq:4_4_Gc} and \eqref{eq:4_4_G} imply
		\[
		\PP_0^f(hH_R\le t-\varepsilon)-o(1)
		\le\PP_x^f(hH_R\le t)
		\le\PP_0^f(hH_R\le t)+o(1),
		\]
		uniformly in \(x,\theta\) and \(t\in[0,1]\). We obtain
		\eqref{eq:clock-limit} by letting \(L\to\infty\) and then
		\(\varepsilon\downarrow0\).

		To prove \eqref{eq:clock-confinement} for the unperturbed drift \(m\),
		we use the Lyapunov function \(V(z)=\exp(\tfrac32\sqrt{1+z^2})\).
		Using \(m(z)z=-|z|\) for \(|z|\ge1\), we obtain
		\[
		\frac{\cL_m V(z)}{V(z)}
		=\frac{3}{4(1+z^2)^{3/2}}+\frac{9z^2}{8(1+z^2)}
		+\frac{3m(z)z}{2\sqrt{1+z^2}}\longrightarrow-\frac38
		\qquad(|z|\to\infty).
		\]
		Consequently, there exist constants \(\nu_1,\nu_2>0\) such that
		\(\cL_m V\le\nu_1-\nu_2V\). We apply It\^o's formula to
		\(e^{\nu_2 s}V(Z_s)\) stopped at \(H_{-A,A}\). Letting \(A\to\infty\)
		and using nonexplosion and Fatou's lemma, we obtain
		\(\EE_0^m V(Z_s)\le e^{-\nu_2s}V(0)+\nu_1/\nu_2\) for all \(s\ge0\).
		It follows that
		\[
		\sup_{s\ge0}\PP_0^m(|Z_s|>\mu_L)
		\le\frac{V(0)+\nu_1/\nu_2}{V(\mu_L)}\longrightarrow0.
		\]
		For the second assertion of \eqref{eq:clock-confinement}, we stop at
		\(H_{-2L}\wedge h^{-1}\wedge H_{-A,A}\) and use
		\(\cL_m V\le\nu_1\). The same localization yields
		\[
		V(-2L)\,\PP_0^m(H_{-2L}\le h^{-1})
		\le \EE_0^m V(Z_{H_{-2L}\wedge h^{-1}})
		\le V(0)+\frac{\nu_1}{h},
		\]
		and hence
		\(
		\PP_0^m(H_{-2L}\le h^{-1})
		\le\bigl(V(0)+\nu_1e^{2L}\bigr)e^{-3L}=O(e^{-L}).
		\)
	\end{proof}

	\section{Separation under adaptive observations}\label{sec:coupling}

	In this section, we prove Proposition~\ref{prop:local}. We first construct two Brownian motions that agree at the
	evaluation times of an adaptive algorithm until it stops or
	completes its \(M\)-th evaluation. Using the estimates in Proposition~\ref{prop:clocks}, we
	then show that one solution can escape from the well while the other
	remains confined.

	\subsection{Resampling under adaptive observations}\label{resample}

	For fixed evaluation times, one can construct two
	Brownian motions that agree at all evaluation times and use
	independent Brownian bridges between them; see \cite{coupling2023}.
	Under adaptive sampling, the evaluation times depend on the
	observations already made. We therefore need to consider the
	conditional law of the unobserved path given the observation
	history; see \cite[Lemma~1]{yaradaptive}.

\begin{figure}[t]
		\centering
		\includegraphics[width=\linewidth]{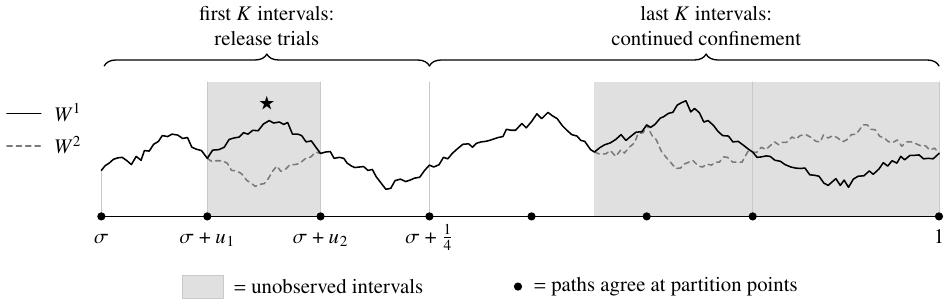}
		\caption{Coupling of \(W^1\) and \(W^2\) with independent Brownian
			bridges on the shaded intervals. The star marks a successful
			release trial.}
		\label{fig:coupling}
	\end{figure}

	We introduce an auxiliary partition of the time interval after
	arrival at the well, determined by the arrival time alone.
	The two Brownian motions agree at the partition points.
	Whenever the algorithm first evaluates the Brownian motion in
	the interior of a partition interval within its first \(M\)
	evaluations, we retain the entire path of the first Brownian
	motion on that interval in the second one. On the remaining
	intervals, we replace the Brownian bridges by independent ones
	(Fig.~\ref{fig:coupling}). Unlike the construction in \cite{hhm}, we use a partition determined by the arrival
	time at the well and resample the Brownian bridges on the
	unobserved intervals to construct a second Brownian motion.

	The choice of the next interval depends only on the information
	already revealed. We use the following lemma
	to verify that resampling preserves the law of the Brownian
	motion and to estimate the probability of a confinement failure
	in the retained intervals.

	We first describe a general resampling construction. Let \(J,M\ge1\)
	be integers, let \(\cE\) be a sub-\(\sigma\)-field of \(\cF\), and let
	\(S\) be a standard Borel space. Consider two \(S^J\)-valued random
	elements
	\[
	V^1=(V_j^1)_{j=1}^J,\qquad V^0=(V_j^0)_{j=1}^J.
	\]
	We reveal coordinates of \(V^1\) adaptively as follows. Set
	\(\cH_0=\cE\) and \(\cV_0=\varnothing\). At step \(k=1,\ldots,M\), let
	\(J_k\) be an \(\cH_{k-1}\)-measurable random variable with values in
	\(\{0,1,\ldots,J\}\) such that \(J_k\notin\cV_{k-1}\) whenever
	\(J_k\ne0\). The value \(J_k=0\) means that no new coordinate is
	revealed, and we take \(V_0^1\) to be a fixed element of \(S\). We then
	define
	\[
	\cV_k=\{J_1,\ldots,J_k\}\setminus\{0\},\qquad
	\cH_k=\cH_{k-1}\vee\sigma(J_k,V_{J_k}^1).
	\]
	After \(M\) steps, we set \(\cV=\cV_M\) and define
	\(V^2=(V_j^2)_{j=1}^J\) by
	\[
	V_j^2=
	\begin{cases}
		V_j^1,&j\in\cV,\\
		V_j^0,&j\notin\cV.
	\end{cases}
	\]

	\begin{lemma}\label{lem:reveal}
		Let \(\nu_1,\ldots,\nu_J\) be \(\cE\)-measurable probability
		kernels on \(S\) and assume that
		\[
		\cL(V^1,V^0\mid\cE)
		=\Bigl(\bigotimes_{j=1}^J\nu_j\Bigr)
		\otimes\Bigl(\bigotimes_{j=1}^J\nu_j\Bigr).
		\]
		Then the following properties hold.
		\begin{enumerate}
			\item[(i)] \(\cL(V^2\mid\cE)=\cL(V^1\mid\cE)\).

			\item[(ii)] Let \(p_0\ge0\) be a constant, and for every \(j\), let
			\(\cC_j\in\cE\vee\sigma(V_j^1)\) satisfy \(\PP(\cC_j\mid\cE)\le p_0\)
			a.s. Then
			\begin{equation}\label{eq:reveal}
				\PP\Bigl(\bigcup_{j\in\cV}\cC_j\,\Big|\,\cE\Bigr)\le Mp_0
				\qquad\text{a.s.}
			\end{equation}
		\end{enumerate}
	\end{lemma}

	\begin{proof}
		We claim that, for every \(k\in\{0,\ldots,M\}\) and every
		\(A\subseteq\{1,\ldots,J\}\),
		\begin{equation}\label{eq:unrevealed-law}
			\cL\bigl((V_j^1)_{j\notin A}\mid\cH_k\bigr)
			=\bigotimes_{j\notin A}\nu_j
			\qquad\text{a.s. on }\{\cV_k=A\}.
		\end{equation}
		We prove the claim by induction on \(k\). For \(k=0\), it follows from
		the assumed conditional product law. Suppose that
		\eqref{eq:unrevealed-law} holds at step \(k-1\) for every \(A\). On
		\(\{\cV_{k-1}=A,J_k=0\}\), we have \(\cV_k=A\) and no new information
		is added, so that the claim holds at step \(k\) on this event.

		Now let \(j\ne0\). On \(\{\cV_{k-1}=A,J_k=j\}\), we have \(j\notin A\)
		and \(\cV_k=A\cup\{j\}\), and this event belongs to \(\cH_{k-1}\). It
		remains to show that revealing \(V_j^1\) does not change the
		conditional law of the remaining coordinates. By \eqref{eq:unrevealed-law} at step \(k-1\), we have
		\[
		\cL\bigl(V_j^1,(V_l^1)_{l\notin A\cup\{j\}}\mid\cH_{k-1}\bigr)
		=\nu_j\otimes\bigotimes_{l\notin A\cup\{j\}}\nu_l.
		\]
		The product law shows that \(V_j^1\) and
		\((V_l^1)_{l\notin A\cup\{j\}}\) are conditionally independent
		given \(\cH_{k-1}\). On this event, the only additional
		information in \(\cH_k\) is that of \(V_j^1\).
		By conditional independence, we have
		\[
		\cL\bigl((V_l^1)_{l\notin A\cup\{j\}}\mid\cH_k\bigr)
		=\cL\bigl((V_l^1)_{l\notin A\cup\{j\}}\mid\cH_{k-1}\bigr)
		=\bigotimes_{l\notin A\cup\{j\}}\nu_l .
		\]
		As \(A\) and \(j\) are arbitrary, \eqref{eq:unrevealed-law}
		holds at step \(k\). This completes the induction.

		\medskip\noindent\emph{Proof of (i).}
		Given \(\cE\), the random elements \(V^0\) and \(V^1\) are
		independent. As
		\(\cE\subseteq\cH_M\subseteq\cE\vee\sigma(V^1)\), we have
		\[
		\cL(V^0\mid\cH_M)=\bigotimes_{j=1}^J\nu_j.
		\]
		On \(\{\cV=A\}\), the retained entries \(V_j^1\), \(j\in A\),
		are \(\cH_M\)-measurable. By the definition of \(V^2\) and
		\eqref{eq:unrevealed-law}, we have for bounded measurable
		functions \(\phi_j\)
		\begin{align*}
			\EE\Bigl[\prod_{j=1}^J\phi_j(V_j^2)\,\Big|\,\cH_M\Bigr]
			&=\prod_{j\in A}\phi_j(V_j^1)
			\prod_{j\notin A}\int\phi_j\,d\nu_j\\
			&=\EE\Bigl[\prod_{j=1}^J\phi_j(V_j^1)\,\Big|\,\cH_M\Bigr]
			\qquad\text{on }\{\cV=A\},
		\end{align*}
		which implies \(\cL(V^2\mid\cH_M)=\cL(V^1\mid\cH_M)\).
		As \(\cE\subseteq\cH_M\), the tower property gives, for every
		Borel set \(B\subseteq S^J\),
		\[
		\begin{aligned}
			\PP(V^2\in B\mid\cE)
			&=\EE[\PP(V^2\in B\mid\cH_M)\mid\cE]\\
			&=\EE[\PP(V^1\in B\mid\cH_M)\mid\cE]\\
			&=\PP(V^1\in B\mid\cE),
		\end{aligned}
		\]
		which completes the proof of (i).

		\medskip\noindent\emph{Proof of (ii).}
		On \(\{J_k=j\}\) with \(j\ne0\), the coordinate \(V_j^1\) has not
		yet been revealed, and \eqref{eq:unrevealed-law} gives
		\(\cL(V_j^1\mid\cH_{k-1})=\nu_j\).
		As \(\cC_j\in\cE\vee\sigma(V_j^1)\), we have
		\[
		\PP(\cC_j\mid\cH_{k-1})
		=\PP(\cC_j\mid\cE)\le p_0
		\qquad\text{a.s. on }\{J_k=j\}.
		\]
		By the definition of \(\cV\),
		\[
		\mathbf1_{\bigcup_{j\in\cV}\cC_j}
		\le\sum_{k=1}^M\sum_{j=1}^J
		\mathbf1_{\{J_k=j\}}\mathbf1_{\cC_j}.
		\]
		The \(\cH_{k-1}\)-measurability of \(J_k\) and the tower
		property give
		\begin{align*}
			\PP\Bigl(\bigcup_{j\in\cV}\cC_j\,\Big|\,\cE\Bigr)
			&\le\sum_{k=1}^M\EE\Bigl[
			\sum_{j=1}^J\mathbf1_{\{J_k=j\}}
			\PP(\cC_j\mid\cH_{k-1})\,\Big|\,\cE\Bigr]\\
			&\le p_0\sum_{k=1}^M\PP(J_k\ne0\mid\cE)\\
			&\le Mp_0.
			\qedhere
		\end{align*}
	\end{proof}

	\subsection{Auxiliary lemmas}

	The exit time estimates in Section~\ref{sec:clocks} are
	obtained for equations driven by standard Brownian motion.
	To make use of these estimates, we will represent the
	Brownian bridges as standard Brownian motions with linear
	perturbations and use the following pathwise comparison lemma.

	\begin{lemma}\label{lem:comparison}
		Let \(w\) be a continuous path with \(w(0)=0\). Suppose that
		\(f_1,f_2\) are globally Lipschitz with \(f_1\le f_2\), and let
		\(z_1\le z_2\). Then the solutions of
		\[
		Y_s^1=z_1+\int_0^s f_1(Y_v^1)\,dv+w(s),\qquad
		Y_s^2=z_2+\int_0^s f_2(Y_v^2)\,dv+w(s)
		\]
		satisfy \(Y_s^1\le Y_s^2\) on their common time interval.
	\end{lemma}

	\begin{proof}
		The difference \(D=Y^1-Y^2\) is absolutely continuous with
		\(D(0)=z_1-z_2\le0\). For almost every \(s\) with \(D_s>0\),
		\[
		D_s'=f_1(Y_s^1)-f_2(Y_s^2)
		\le f_2(Y_s^1)-f_2(Y_s^2)
		\le\ell D_s,
		\]
		where \(\ell\) is a Lipschitz constant of \(f_2\).
		We then have \((D^+)'\le\ell D^+\) almost everywhere.
		Gr\"onwall's inequality and \(D^+(0)=0\) give \(D^+=0\).
	\end{proof}

	To obtain a separation of at least \(d/2\), we also need to
	control the motion of the solution after it escapes from the
	well. For this purpose, under the local hypotheses of
	Proposition~\ref{prop:local}, set
	\[
	\ybar=r+h(L+1),\qquad \yrel=r+2hL,\qquad \yout=r+2d.
	\]
	If \(2hL<d/4\), then
	\[
	r<r+hL<\ybar<\yrel<r+d/4<r+d<\yout,
	\]
	and \(a=1\), \(b=\sqrt h\) on \([\ybar,\yout]\).
	We have the following lemma.

	\begin{lemma}\label{lem:advance}
		Under the assumptions of Proposition~\ref{prop:local},
		suppose that \(2hL<d/4\) and \(2h^{1/4}<d\), the following assertions hold.
		\begin{enumerate}
			\item[(i)] For the solution started at \(\yrel\) and
			driven by a standard Brownian motion \(B\), let \(\cT_y\)
			be the first hitting time of \(y\), i.e.,
			$
			\cT_y=\inf\{t\ge0:X_t=y\}.
			$ Then
			\begin{equation}\label{eq:advance}
				\PP(\cT_{\yout}\le4d)
				\ge1-e^{-2(L-1)}
				-\PP\Bigl(\sup_{0\le s\le4d}|B_s|>h^{-1/4}\Bigr),
			\end{equation}
			where \(B\) is a standard Brownian motion.

			\item[(ii)]Let \(X\), \(W\) and \(\sigma\) be as in
			Proposition~\ref{prop:local}. On the event
			\(\{\sup_{\sigma\le t\le1}|W_t-W_\sigma|\le h^{-1/4}\}\),
			if \(X_v=\yout\) for some \(v\in[\sigma,1]\), then
			\(X_t>r+d\) for all \(t\in[v,1]\), a.s.
		\end{enumerate}
	\end{lemma}

	\begin{proof}
		\emph{Proof of (i).}
		We first estimate the probability that the solution returns to
		\(\ybar\) before reaching \(\yout\).
		Set \(\zeta=\cT_{\ybar}\wedge\cT_{\yout}\).
		Up to time \(\zeta\), the solution is given by
		\[
		X_s=\yrel+s+\sqrt h\,B_s.
		\]
		The strong law \(B_s/s\to0\) as \(s\to\infty\) implies that
		\(\zeta<\infty\) a.s.
		To estimate the probability of reaching \(\ybar\) before \(\yout\),
		we introduce the function
		\[
		\phi(y)=\exp(-2(y-\ybar)/h),
		\]
		which satisfies \(\tfrac h2\phi''+\phi'=0\).
		Applying It\^o's formula to \(\phi(X_{s\wedge\zeta})\) and
		taking expectations, we obtain
		\[
		\EE[\phi(X_{s\wedge\zeta})]=\phi(\yrel).
		\]
		Letting \(s\to\infty\) and using the bounded convergence theorem,
		we obtain
		\begin{align*}
			e^{-2(L-1)}
			&=\phi(\yrel)\\
			&=\PP(\cT_{\ybar}<\cT_{\yout})
			+\phi(\yout)\PP(\cT_{\yout}<\cT_{\ybar})\\
			&\ge\PP(\cT_{\ybar}<\cT_{\yout}).
		\end{align*}

		We next show that the exit time from \((\ybar,\yout)\)
		is at most \(4d\) on the event
		\(\{\sup_{0\le s\le4d}|B_s|\le h^{-1/4}\}\).
		Indeed, on the intersection of this event with
		\(\{\zeta>4d\}\), we have
		\[
		X_{4d}-\yrel
		=4d+\sqrt h\,B_{4d}
		\ge4d-h^{1/4}>2d>\yout-\yrel,
		\]
		which contradicts \(\zeta>4d\). It follows that
		\[
		\{\cT_{\yout}>4d\}
		\subseteq
		\{\cT_{\ybar}<\cT_{\yout}\}
		\cup
		\Bigl\{\sup_{0\le s\le4d}|B_s|>h^{-1/4}\Bigr\}.
		\]
		Taking probabilities and using the above estimate proves
		\eqref{eq:advance}.

		\medskip\noindent
		\emph{Proof of (ii).}
		Suppose that \(X_v=\yout\) for some \(v\in[\sigma,1]\), and that the
		solution hits \(r+d\) in \([v,1]\). Let \(t\) be the first such hitting
		time, and let \(s\) be the last time before \(t\) at which the solution
		equals \(\yout\), that is,
		\[
		t=\inf\{q\in[v,1]:X_q=r+d\},\qquad
		s=\sup\{q\in[v,t]:X_q=\yout\}.
		\]
		By continuity of \(X\), we have \(s<t\), \(X_s=\yout\) and
		\(X_t=r+d\), and the solution stays in \((r+d,\yout)\) on \((s,t)\).

		As $s$ is not necessarily a stopping time, we argue via the quadratic
		variation. Put
		\[
		N_q=\int_0^q\bigl(b(X_z)-\sqrt h\bigr)\,dW_z,\qquad q\in[0,1].
		\]
		Since $b=\sqrt h$ on $[r+d,\yout]$ and $X_q\in[r+d,\yout]$ for
		$q\in[s,t]$, the quadratic variation $\langle N\rangle$ is constant on
		$[s,t]$. Almost surely, the intervals of constancy of a continuous local
		martingale and of its quadratic variation coincide
		\cite[Chapter~IV, Proposition~1.13]{RevuzYor1999}, so $N_t=N_s$.
		As $a=1$ on $[r+d,\yout]$, the integral form of (1.1) yields
		\[
		-d=X_t-X_s=(t-s)+\sqrt h\,(W_t-W_s).
		\]
		On the event
		\(\{\sup_{\sigma\le q\le1}|W_q-W_\sigma|\le h^{-1/4}\}\),
		we obtain
		\[
		-d=(t-s)+\sqrt h\,(W_t-W_s)\ge-2h^{1/4}>-d,
		\]
		which is impossible. As a result, the solution does not reach \(r+d\)
		on \([v,1]\), that is, \(X_t>r+d\) for all \(t\in[v,1]\).
	\end{proof}

	To apply the estimates in Proposition~\ref{prop:clocks}
	conditionally on \((\cP,\xi)\), we need the following lemma.
	\begin{lemma}\label{lem:conditional-solution}
		Let \(\cH\) be a \(\sigma\)-field and \(q\) be a finite
		nonnegative \(\cH\)-measurable random variable.
		Let \((B_s)_{0\le s\le q}\) be a continuous process with
		\(B_0=0\) such that
		\[
		\cL(B_{\cdot\wedge q}\mid\cH)
		=\left.\cL(\beta_{\cdot\wedge t})\right|_{t=q}
		\qquad\text{a.s.},
		\]
		where \(\beta\) is a standard Brownian motion.
		For \(x\in\R\) and a bounded globally Lipschitz function
		\(f:\R\to\R\), let \(Y\) be the solution of
		\[
		Y_s=x+\int_0^s f(Y_v)\,dv+B_s,\qquad 0\le s\le q.
		\]
		Then
		\[
		\cL(Y_{\cdot\wedge q}\mid\cH)
		=\left.\cL_{\PP_x^f}(Z_{\cdot\wedge t})\right|_{t=q}
		\qquad\text{a.s.}
		\]
		where \(\PP_x^f\) and the coordinate process \(Z\) are as in
		Section~\ref{sec:clocks}.
	\end{lemma}

	\begin{proof}
		For every \(w\in C([0,\infty),\R)\) with \(w(0)=0\), let \(\Phi(w)\)
		be the unique solution of
		\[
		\Phi(w)_s=x+\int_0^s f\bigl(\Phi(w)_v\bigr)\,dv+w(s),\qquad s\ge0.
		\]
		By Gr\"onwall's inequality, \(\Phi\) is continuous with respect to
		the topology of uniform convergence on compact intervals. In
		particular, the map \((t,w)\mapsto\Phi(w)_{\cdot\wedge t}\) is
		measurable. By uniqueness of the solution,
		\[
		Y_{\cdot\wedge q}=\Phi(B_{\cdot\wedge q})_{\cdot\wedge q}.
		\]
		As \(q\) is \(\cH\)-measurable, the assumed conditional law of
		\(B_{\cdot\wedge q}\) gives
		\[
		\cL(Y_{\cdot\wedge q}\mid\cH)
		=\cL\bigl(\Phi(\beta_{\cdot\wedge t})_{\cdot\wedge t}\bigr)\big|_{t=q}
		=\PP_x^f\circ(Z_{\cdot\wedge t})^{-1}\big|_{t=q},
		\]
		where the last equality follows from uniqueness of the solution and
		the definition of \(\PP_x^f\).
	\end{proof}

	\subsection{Proof of Proposition~\ref{prop:local}}

	For given \(d\in(0,1/32)\), \(M\ge1\) and an adaptive
	algorithm, we prove (i) and (ii) of
	Proposition~\ref{prop:local} in Steps~1 and~2 by constructing
	two coupled Brownian motions. The proof of (iii) is given
	in Steps~3--6.

	\begin{proof}[\textbf{Proof of Proposition~\ref{prop:local}}]
		\mbox{}\\
		\medskip\noindent\emph{Step 1: construction of the coupled Brownian motions.}
		Recall that \(\sigma=\inf\{t\ge0:X_t=r\}\wedge\tfrac14\) and
		\(\cP=(\sigma,(W_{t\wedge\sigma})_{0\le t\le1})\). Note that
		\(X_\sigma\) is \(\sigma(\cP)\)-measurable by
		Lemma~\ref{lem:solution-map}. Moreover, by the strong Markov property
		at \(\sigma\) and the independence of \(\xi\) and \(W\), the process
		\((W_{\sigma+u}-W_\sigma)_{0\le u\le1-\sigma}\) is, conditionally on
		\((\cP,\xi)\), a standard Brownian motion on \([0,1-\sigma]\).

		Let \(K\ge1\) be an integer, which will be chosen at the end of the
		proof. Measuring time from \(\sigma\), we divide each of \([0,1/4]\)
		and \([1/4,1-\sigma]\) into \(K\) intervals of equal length. To be
		precise, put
		\[
		u_j=
		\begin{cases}
			j/(4K),&0\le j\le K,\\
			1/4+(j-K)(3/4-\sigma)/K,&K\le j\le2K,
		\end{cases}
		\]
		and \(\Delta_j=u_j-u_{j-1}\) for \(j\in\{1,\ldots,2K\}\). Then
		\(u_K=1/4\), \(u_{2K}=1-\sigma\) and \(\Delta_j\in[1/(4K),1/K]\) for
		all \(j\). In the original time, the \(j\)-th interval is
		\([\sigma+u_{j-1},\sigma+u_j]\), and the partition depends only on
		\(\sigma\).

		Let \(G_1,\ldots,G_{2K}\sim\mathcal N(0,1)\), and let \(V_j^1,V_j^0\),
		\(j\in\{1,\ldots,2K\}\), be standard Brownian motions on \([0,1]\), all
		independent of each other and of \((\cP,\xi)\). Such random elements
		exist after enlarging the probability space if necessary. On the
		\(j\)-th interval, we only use the restrictions of \(V_j^1\) and
		\(V_j^0\) to \([0,\Delta_j]\).

		The second path is obtained from the first one by replacing it inside
		some of these intervals, while keeping its values at the partition
		points. To this end, we fix the increment over each interval and use
		it for both paths. For \(j\in\{1,\ldots,2K\}\) and every continuous
		\(w\) with \(w(0)=0\), put
		\begin{equation}\label{eq:local-bridge}
			\beta_j(w;u)=w(u)-\frac{u}{\Delta_j}w(\Delta_j)
			+\frac{u}{\sqrt{\Delta_j}}G_j,
			\qquad 0\le u\le\Delta_j.
		\end{equation}
		Observe that the first two terms on the right-hand side of
		\eqref{eq:local-bridge} yield a Brownian bridge on \([0,\Delta_j]\) if
		\(w\) is a Brownian motion, and that
		\(\beta_j(w;\Delta_j)=\sqrt{\Delta_j}G_j\) for every \(w\).

		Let \(W^1\) coincide with the sampled stopped path on \([0,\sigma]\),
		and denote by \(W_\sigma\) its value at time \(\sigma\). For
		\(j\in\{1,\ldots,2K\}\), put
		\begin{equation}\label{eq:local-concatenation}
			W^1_{\sigma+u_{j-1}+u}=W_\sigma+\sum_{l<j}\sqrt{\Delta_l}\,G_l
			+\beta_j(V_j^1;u),\qquad 0\le u\le\Delta_j.
		\end{equation}
		In particular,
		\(W^1_{\sigma+u_j}=W_\sigma+\sum_{l=1}^j\sqrt{\Delta_l}\,G_l\) for all
		\(j\in\{0,\ldots,2K\}\).

		We run the algorithm on \((\xi,W^1)\) and denote by \(D_k^1\),
		\(t_k^1\) and \(N^1\) the corresponding observation histories,
		evaluation times and number of evaluations. We apply the construction
		of Section~\ref{resample} with \(J=2K\), \(S=C_0([0,1],\R)\) and
		\[
		\cE=\sigma(\cP,\xi,G_1,\ldots,G_{2K}),\qquad \cH_0=\cE,\qquad
		\cV_0=\varnothing.
		\]
		For \(k\in\{1,\ldots,M\}\), let \(J_k=j\) if the \(k\)-th evaluation
		takes place and \(t_k^1\in(\sigma+u_{j-1},\sigma+u_j)\) for some
		\(j\notin\cV_{k-1}\), and let \(J_k=0\) otherwise. The sets \(\cV_k\)
		and the \(\sigma\)-fields \(\cH_k\) are then defined as in
		Section~\ref{resample}, with \(V_0^1\equiv0\).

		Next, we show that \(J_k\) is \(\cH_{k-1}\)-measurable for every
		\(k\in\{1,\ldots,M\}\). By construction and
		\eqref{eq:local-concatenation}, the values of \(W^1\) on \([0,\sigma]\),
		at the partition points and on the intervals indexed by \(\cV_{k-1}\)
		are \(\cH_{k-1}\)-measurable. Using the measurability of \(\chi_k\)
		and \(\varphi_k\), one obtains by induction on \(k\) that
		\[
		\sigma\bigl(\xi,D^1_{(k-1)\wedge N^1}\bigr)\subseteq\cH_{k-1},
		\qquad \{N^1<k\}\in\cH_{k-1},
		\]
		and the definition of \(J_k\) shows that \(J_k\) is
		\(\cH_{k-1}\)-measurable.

		Put \(\cV=\cV_M\), and note that \(|\cV|\le M\). As in
		Section~\ref{resample}, let \(V_j^2=V_j^1\) for \(j\in\cV\) and
		\(V_j^2=V_j^0\) for \(j\notin\cV\). We define \(W^2=W^1\) on
		\([0,\sigma]\) and, for \(j\in\{1,\ldots,2K\}\),
		\[
		W^2_{\sigma+u_{j-1}+u}=W^1_{\sigma+u_{j-1}}+\beta_j(V_j^2;u),
		\qquad 0\le u\le\Delta_j.
		\]
		Finally, in order to apply Lemma~\ref{lem:solution-map}, we extend
		\(W^1\) and \(W^2\) beyond time one by two independent standard
		Brownian motions, which are independent of all random elements
		introduced above.

		\medskip\noindent\emph{Step 2: proof of (i) and (ii).}
		Let \(\mathbb W\) denote the Wiener measure on \(C_0([0{,}1],\R)\), and
		put \(V^i=(V_j^i)_{j=1}^{2K}\) for \(i\in\{1,2\}\) and
		\(G=(G_1,\ldots,G_{2K})\). By Lemma~\ref{lem:reveal}(i) with
		\(\nu_j=\mathbb W\) for all \(j\), we have
		\[
		\cL(V^2\mid\cE)=\cL(V^1\mid\cE)=\bigotimes_{j=1}^{2K}\mathbb W
		\qquad\text{a.s.}
		\]
		Note that \(\cP\), \(\xi\) and \(G\) are \(\cE\)-measurable. We
		therefore obtain
		\[
		\cL(V^2,G\mid\cP,\xi)=\cL(V^1,G\mid\cP,\xi)
		=\Bigl(\bigotimes_{j=1}^{2K}\mathbb W\Bigr)
		\otimes\Bigl(\bigotimes_{j=1}^{2K}\mathcal N(0,1)\Bigr)
		\qquad\text{a.s.}
		\]

		Next, fix \(j\in\{1,\ldots,2K\}\). Observe that \(\Delta_j\) is
		\(\sigma(\cP,\xi)\)-measurable. By \eqref{eq:local-bridge},
		conditionally on \((\cP,\xi)\), the process \(\beta_j(V_j^1;\cdot)\) is
		a centred Gaussian process on \([0,\Delta_j]\) with
		\[
		\EE\bigl[\beta_j(V_j^1;u)\,\beta_j(V_j^1;v)\bigm|\cP,\xi\bigr]
		=\min(u,v)-\frac{uv}{\Delta_j}+\frac{uv}{\Delta_j}=\min(u,v)
		\]
		for all \(u,v\in[0,\Delta_j]\). By the above equality of conditional
		laws, the same holds for \(\beta_j(V_j^2;\cdot)\). Moreover, for
		\(i\in\{1,2\}\), the processes
		\(\beta_1(V_1^i;\cdot),\ldots,\beta_{2K}(V_{2K}^i;\cdot)\) are
		conditionally independent given \((\cP,\xi)\). Taking into account the
		extension beyond time one, we conclude that, conditionally on
		\((\cP,\xi)\), the processes
		\[
		(W^1_{\sigma+u}-W_\sigma)_{u\ge0}
		\qquad\text{and}\qquad
		(W^2_{\sigma+u}-W_\sigma)_{u\ge0}
		\]
		are standard Brownian motions. By the strong Markov property at \(\sigma\), the same holds for \((W_{\sigma+u}-W_\sigma)_{u\ge0}\).
		Observe further that \(W^1=W^2=W\) on \([0,\sigma]\). We thus have
		\[
		\cL(W^1\mid\cP,\xi)=\cL(W^2\mid\cP,\xi)=\cL(W\mid\cP,\xi),
		\]
		and consequently
		\[
		\cL(\cP,\xi,W^1)=\cL(\cP,\xi,W^2)=\cL(\cP,\xi,W).
		\]
		By Lemma~\ref{lem:solution-map}(i), we have \(X_t^1=X_t^2=X_t\) for
		all \(t\in[0,\sigma]\), a.s., and the definition of \(\sigma\) yields
		\[
		\sigma^1=\sigma^2=\sigma,\qquad \cP^1=\cP^2=\cP\qquad\text{a.s.}
		\]
		This completes the proof of (i).

		It remains to prove (ii). Let \(t_k^2\) denote the evaluation times of
		the algorithm applied to \((\xi,W^2)\). We show by induction on \(k\)
		that \(D_k^1=D_k^2\) for all \(k\in\{0,\ldots,N^1\wedge M\}\). Clearly,
		\(D_0^1=D_0^2=\varnothing\). Let \(k\in\{0,\ldots,M-1\}\) and assume
		that \(D_k^1=D_k^2\). Then \(\chi_k(\xi,D_k^1)=\chi_k(\xi,D_k^2)\). If
		\(\chi_k(\xi,D_k^1)=1\), then
		\[
		t_{k+1}^1=\varphi_k(\xi,D_k^1)=\varphi_k(\xi,D_k^2)=t_{k+1}^2.
		\]
		Note that \(k+1\le M\). The time \(t_{k+1}^1\) therefore lies in
		\([0,\sigma]\), is a partition point, or lies in an interval indexed by
		\(\cV\). By construction, \(W^1\) and \(W^2\) coincide at such times,
		which yields \(W^1_{t_{k+1}^1}=W^2_{t_{k+1}^2}\) and
		\(D_{k+1}^1=D_{k+1}^2\). The induction is complete. As a consequence,
		the decisions of the two runs coincide up to step \(N^1\wedge M\), and
		\(N^1\wedge M=N^2\wedge M\), a.s. This proves (ii). In particular,
		\[
		\{N^1>M\}=\{N^2>M\}\qquad\text{a.s.}
		\]

		\medskip\noindent\emph{Step 3: auxiliary processes and comparison.}
		From now on, we work conditionally on \((\cP,\xi)\) on
		\(\{X_\sigma=r\}\). In the original model,
		Lemma~\ref{lem:solution-map}(iii) yields
		\(X_{\sigma+\cdot}=\mathcal X(r,W_{\sigma+\cdot}-W_\sigma)\) on
		\(\{X_\sigma=r\}\). By the joint law identity in Step~2, the same holds
		for \((X^1,W^1)\) and for \((X^2,W^2)\). Given \((\cP,\xi)\), each
		solution after \(\sigma\) is therefore the solution started at \(r\)
		and driven by its own Brownian increments. Note that the two solutions
		need not be driven by Brownian motions with respect to a common
		filtration.

		Observe that, on the \(j\)-th partition interval, \(W^1\) and \(W^2\)
		have the same increment \(\sqrt{\Delta_j}G_j\).
		The two paths on this interval are therefore not independent
		given \((\cP,\xi)\). Conditioning on this increment would lead to
		Brownian bridges, to which Proposition~\ref{prop:clocks} does not
		apply. In microscopic time, however, the correction by this increment
		is linear, that is, it adds a constant to the drift on each interval.
		On an event of conditional probability close to one, this constant is
		small, and we compare the coupled processes with processes driven by
		the independent paths and with deterministic drift perturbations.

		On the platform \([r-d,r+2d]\), we have \(a(x)=g_L((x-r)/h)\) and
		\(b(x)=\sqrt h\). By \eqref{eq:micro}, up to the respective first exits
		from the platform,
		\[
		\begin{aligned}
			\frac{X^1_{\sigma+hs}-r}{h}
			&=\int_0^s g_L\Bigl(\frac{X^1_{\sigma+hv}-r}{h}\Bigr)\,dv
			+\frac{W^1_{\sigma+hs}-W^1_\sigma}{\sqrt h},\\
			\frac{X^2_{\sigma+hs}-r}{h}
			&=\int_0^s g_L\Bigl(\frac{X^2_{\sigma+hv}-r}{h}\Bigr)\,dv
			+\frac{W^2_{\sigma+hs}-W^2_\sigma}{\sqrt h}.
		\end{aligned}
		\]
		We introduce auxiliary processes on \([0,(1-\sigma)/h]\) by
		\begin{equation}\label{eq:aux}
			Z_s^1=\int_0^s g_L(Z_v^1)\,dv+\frac{W^1_{\sigma+hs}-W^1_\sigma}{\sqrt h},\qquad
			Z_s^2=\int_0^s m(Z_v^2)\,dv+\frac{W^2_{\sigma+hs}-W^2_\sigma}{\sqrt h}.
		\end{equation}
		By Step~2 and Brownian scaling, we can apply
		Lemma~\ref{lem:conditional-solution} with
		\(\cH=\sigma(\cP,\xi)\) and \(q=(1-\sigma)/h\) to obtain
		\[
		\begin{aligned}
			\cL(Z^1_{\cdot\wedge q}\mid\cP,\xi)
			&=\left.\cL_{\PP_0^{g_L}}(Z_{\cdot\wedge t})\right|_{t=q},\\
			\cL(Z^2_{\cdot\wedge q}\mid\cP,\xi)
			&=\left.\cL_{\PP_0^m}(Z_{\cdot\wedge t})\right|_{t=q}.
		\end{aligned}
		\]
		Note that the microscopic platform is \([-d/h,2d/h]\). We take \(L\)
		so large that \(2hL<d/4\), which implies
		\([-2L,2L]\subset(-d/h,2d/h)\). As left cutoff, we use the level
		\(-2L\). By \eqref{eq:clock-confinement}, the confining dynamics
		reaches this level before physical time one only with probability
		\(O(e^{-L})\), whereas the level \(-L\) is reached with probability
		close to \(1-e^{-\lc}\). We seek an event of conditional probability
		bounded away from zero on which
		\begin{equation}\label{eq:target-event}
			\begin{aligned}
				\max_{0\le s\le1/(4h)}Z_s^1&\ge2L,\qquad
				\max_{0\le s\le(1-\sigma)/h}Z_s^2<L,\\
				\min_{0\le s\le(1-\sigma)/h}Z_s^1&>-2L,\qquad
				\min_{0\le s\le(1-\sigma)/h}Z_s^2>-2L.
			\end{aligned}
		\end{equation}
		In microscopic time, the partition points are \(u_j/h\) with \(u_K/h=1/(4h)\).

		Let \(j\in\{1,\ldots,2K\}\), and let \(w\) be a path used on the
		\(j\)-th interval. In microscopic time \(s\), measured from the left
		endpoint of this interval, \eqref{eq:local-bridge} yields
		\[
		\frac{\beta_j(w;hs)}{\sqrt h}=\frac{w(hs)}{\sqrt h}
		+s\sqrt{\frac h{\Delta_j}}\Bigl(G_j-\frac{w(\Delta_j)}{\sqrt{\Delta_j}}\Bigr),
		\qquad 0\le s\le\Delta_j/h.
		\]
		For \(w=V_j^1\) or \(w=V_j^0\),
		the first term on the right-hand side is a standard
		Brownian motion conditionally on \((\cP,\xi)\).
		The second term is the constant drift perturbation described above.
		To bound this perturbation, define the event
		\[
		\mathcal G=\bigcap_{j=1}^{2K}\Bigl\{|G_j|\le|\log h|,\
		\frac{|V_j^0(\Delta_j)|}{\sqrt{\Delta_j}}\le|\log h|,\
		\frac{|V_j^1(\Delta_j)|}{\sqrt{\Delta_j}}\le|\log h|\Bigr\},
		\]
		here \(K\) is fixed. As \(|\log h|=2L\), the union bound gives
		\(\PP(\mathcal G^c\mid\cP,\xi)\le6K\,\PP(|G_1|>2L)=:\varepsilon_3(L,K)\), and the
		right-hand side tends to zero as \(L\to\infty\). On \(\mathcal G\), the
		absolute value of the drift perturbation is at most
		\[
		2\sqrt{h/\Delta_j}\,|\log h|\le4\sqrt{Kh}\,|\log h|=:\eta
		\]
		for \(w\in\{V_j^1,V_j^0\}\), and hence also for \(w=V_j^2\). Note that
		\(L\eta=8\sqrt K L^2e^{-L}\to0\). Finally, put \(\mu_L=\sqrt L\), so
		that \(\mu_L\to\infty\) and \(\mu_L/L\to0\).

		Next, we introduce comparison processes with deterministic initial
		values and deterministic drift perturbations. For
		\(j\in\{1,\ldots,K\}\), the release trial \(R_j\), and for
		\(j\in\{1,\ldots,2K\}\), the confinement trials \(C_j^0\) and
		\(C_j^1\), are defined as the solutions on \([0,\Delta_j/h]\) of
		\begin{equation}\label{eq:trials}
			\begin{aligned}
				R_j(s)&=-\mu_L+\int_0^s\bigl(g_L(R_j(v))-\eta\bigr)\,dv+\frac{V_j^1(hs)}{\sqrt h},\\
				C_j^0(s)&=\mu_L+\int_0^s\bigl(m(C_j^0(v))+\eta\bigr)\,dv+\frac{V_j^0(hs)}{\sqrt h},\\
				C_j^1(s)&=\mu_L+\int_0^s\bigl(m(C_j^1(v))+\eta\bigr)\,dv+\frac{V_j^1(hs)}{\sqrt h}.
			\end{aligned}
		\end{equation}
		The release trial succeeds and the confinement trials fail on the
		events
		\[
		\cR_j=\Bigl\{\max_{s\le\Delta_j/h}R_j(s)\ge2L\Bigr\}
		\quad\text{and}\quad
		\cC_j^i=\Bigl\{\max_{s\le\Delta_j/h}C_j^i(s)\ge L\Bigr\},\ i\in\{0,1\},
		\]
		respectively.
		On the \(j\)-th interval, the global microscopic time is
		\(u_{j-1}/h+s\). On \(\mathcal G\), the corrected drift of \(Z^1\) on this interval
		is at least \(g_L-\eta\), and that of \(Z^2\) is at most
		\(m+\eta\).
		For \(1\le j\le 2K\), let \(C_j^2=C_j^1\) if \(j\in\cV\)
		and \(C_j^2=C_j^0\) otherwise.
		Applying Lemma~\ref{lem:comparison} with the same
		uncorrected driver, we obtain, for \(0\le s\le\Delta_j/h\),
		\begin{equation}\label{eq:comparisons}
			\begin{aligned}
				Z^1_{u_{j-1}/h+s}&\ge R_j(s)
				&&\text{if }Z^1_{u_{j-1}/h}\ge-\mu_L,\quad 1\le j\le K,\\
				Z^2_{u_{j-1}/h+s}&\le C_j^2(s)
				&&\text{if }Z^2_{u_{j-1}/h}\le\mu_L,\quad 1\le j\le2K.
			\end{aligned}
		\end{equation}
		In Step~5, we show that the above initial value conditions
		hold and that both \(Z^1\) and \(Z^2\) stay above \(-2L\),
		with conditional probability tending to one as \(L\to\infty\).

		\medskip\noindent\emph{Step 4: independent release and confinement trials.}
		In this step, we consider the release trials \(R_1,\ldots,R_K\) and the
		confinement trials \(C_1^0,\ldots,C_{2K}^0\), which are driven by
		\(V^1\) and by the independent array \(V^0\), respectively. Using Step~3, Lemma~\ref{lem:conditional-solution} and
		Proposition~\ref{prop:clocks} with \(\delta_L=L\eta\), we obtain
		\begin{align*}
			\PP(\cR_j^c\mid\cP,\xi)
			&=\PP_{-\mu_L}^{g_L-\eta}(hH_{2L}>\Delta_j)=e^{-\lr\Delta_j}+o(1),\\
			\PP\bigl((\cC_j^0)^c\mid\cP,\xi\bigr)
			&=\PP_{\mu_L}^{m+\eta}(hH_L>\Delta_j)=e^{-\lc\Delta_j}+o(1),
		\end{align*}
		where the \(o(1)\)-terms are bounded in absolute value by
		\[
		\begin{aligned}
		\varepsilon_1(L,K)=\sup_{t\in[0,1]}\max\bigl\{&|\PP_{-\mu_L}^{g_L-\eta}(hH_{2L}>t)-e^{-\lr t}|,\\
		&|\PP_{\mu_L}^{m+\eta}(hH_L>t)-e^{-\lc t}|\bigr\},
		\end{aligned}
		\]
		and \(\varepsilon_1(L,K)\to0\) as \(L\to\infty\). Moreover,
		the events \(\cR_1,\ldots,\cR_K\) and \(\cC_1^0,\ldots,\cC_{2K}^0\) are
		conditionally independent given \((\cP,\xi)\), as each of them depends
		on a different member of the independent arrays \(V^1\) and \(V^0\).
		For fixed \(K\), using \(\sum_{j=1}^K\Delta_j=1/4\) and
		\(\sum_{j=1}^{2K}\Delta_j=1-\sigma\), and \(|\prod_ia_i-\prod_ib_i|\le\sum_i|a_i-b_i|\) for \(a_i,b_i\in[0,1]\), we obtain
		\begin{equation}\label{eq:main-product}
			\begin{aligned}
				\PP\Bigl(\Bigl(\bigcup_{j=1}^K\cR_j\Bigr)\cap\bigcap_{j=1}^{2K}(\cC_j^0)^c\,\Big|\,\cP,\xi\Bigr)
				&\ge(1-e^{-\lr/4})e^{-\lc(1-\sigma)}-3K\varepsilon_1(L,K)\\
				&\ge(1-e^{-\lr/4})e^{-\lc}-3K\varepsilon_1(L,K).
			\end{aligned}
		\end{equation}
		Note that the main term in \eqref{eq:main-product} does not depend on
		\(K\).

		\medskip\noindent\emph{Step 5: probability bounds for exceptional events.}
		On the retained intervals, \(Z^2\) is compared with \(C_j^1\) rather
		than \(C_j^0\). It therefore remains to bound the probability of
		\(\bigcup_{j\in\cV}\cC_j^1\), in addition to the events mentioned at
		the end of Step~3.

		Let \(j\in\{1,\ldots,2K\}\). Then \(V_j^1\) is independent of \(\cE\).
		Moreover, \(\Delta_j\le1/K\) is \(\cE\)-measurable. By
		Lemma~\ref{lem:conditional-solution} and
		Proposition~\ref{prop:clocks}, we obtain
		\[
		\PP(\cC_j^1\mid\cE)=\PP_{\mu_L}^{m+\eta}(hH_L\le\Delta_j)
		\le1-e^{-\lc\Delta_j}+\varepsilon_1(L,K)\le\frac{\lc}{K}+\varepsilon_1(L,K).
		\]
		Since \(\cC_j^1\in\cE\vee\sigma(V_j^1)\) and each new index is chosen
		before the corresponding path is revealed, Lemma~\ref{lem:reveal}(ii)
		and the tower property yield
		\[
		\PP\Bigl(\bigcup_{j\in\cV}\cC_j^1\,\Big|\,\cP,\xi\Bigr)
		\le\frac{M\lc}{K}+M\varepsilon_1(L,K).
		\]
		Note that this term accounts for the adaptive evaluations.

		Next, we consider the starting conditions and the excursions to
		\(-2L\). Put
		\begin{align*}
			\cB={}&\bigcup_{j=1}^{2K}\bigl(\{Z^1_{u_{j-1}/h}<-\mu_L\}\cup\{Z^2_{u_{j-1}/h}>\mu_L\}\bigr)\\
			&\cup\Bigl\{\min_{s\le(1-\sigma)/h}Z_s^1\le-2L\Bigr\}
			\cup\Bigl\{\min_{s\le(1-\sigma)/h}Z_s^2\le-2L\Bigr\}.
		\end{align*}
		The estimates \eqref{eq:clock-confinement} concern the drift \(m\). In
		order to use them for \(Z^1\), let
		\[
		Z_s^3=\int_0^s m(Z_v^3)\,dv+\frac{W^1_{\sigma+hs}-W^1_\sigma}{\sqrt h},
		\qquad 0\le s\le(1-\sigma)/h.
		\]
		Since \(m\le g_L\) and \(Z^3\) and \(Z^1\) have the same driver and the
		same initial value, Lemma~\ref{lem:comparison} yields \(Z^3\le Z^1\).
		By the same argument as in Step~3, \(Z^3\) and \(Z^2\)
		have the same conditional law given \((\cP,\xi)\). Since the partition points are
		\(\sigma(\cP,\xi)\)-measurable, we obtain, for all
		\(j\in\{1,\ldots,2K\}\),
		\begin{align*}
			\PP(Z^1_{u_{j-1}/h}<-\mu_L\mid\cP,\xi)
			&\le\PP(Z^3_{u_{j-1}/h}<-\mu_L\mid\cP,\xi)
			=\PP_0^m(Z_{u_{j-1}/h}<-\mu_L),\\
			\PP(Z^2_{u_{j-1}/h}>\mu_L\mid\cP,\xi)
			&=\PP_0^m(Z_{u_{j-1}/h}>\mu_L),
		\end{align*}
		and
		\begin{align*}
			\PP\Bigl(\min_{s\le(1-\sigma)/h}Z_s^1\le-2L\,\Big|\,\cP,\xi\Bigr)
			&\le\PP\Bigl(\min_{s\le(1-\sigma)/h}Z_s^3\le-2L\,\Big|\,\cP,\xi\Bigr)\\
			&=\PP_0^m\bigl(H_{-2L}\le(1-\sigma)/h\bigr).
		\end{align*}
		Similarly, the probability that \(Z^2\) reaches \(-2L\) before time
		\((1-\sigma)/h\) is equal to \(\PP_0^m(H_{-2L}\le(1-\sigma)/h)\).
		Since \((1-\sigma)/h\le1/h\), the
		union bound and \eqref{eq:clock-confinement} yield
		\[
		\PP(\cB\mid\cP,\xi)
		\le4K\sup_{s\ge0}\PP_0^m(|Z_s|>\mu_L)+2\,\PP_0^m(H_{-2L}\le1/h)=:\varepsilon_2(L,K)
		\]
		with \(\varepsilon_2(L,K)\to0\) as \(L\to\infty\).

		\medskip\noindent\emph{Step 6: separation of the two solutions.}
		Put
		\[
		\mathcal J=\Bigl(\bigcup_{j=1}^K\cR_j\Bigr)\cap\bigcap_{j=1}^{2K}(\cC_j^0)^c
		\cap\bigcap_{j\in\cV}(\cC_j^1)^c\cap\mathcal G\cap\cB^c .
		\]
		Note that \(\mathcal J\) requires all trials \(C_j^0\) to stay below
		\(L\), not only those with \(j\notin\cV\). This allows us to use
		\eqref{eq:main-product}. By Steps~3--5, we obtain
		\begin{align*}
			\PP(\mathcal J\mid\cP,\xi)
			&\ge\PP\Bigl(\Bigl(\bigcup_{j=1}^K\cR_j\Bigr)\cap\bigcap_{j=1}^{2K}(\cC_j^0)^c\,\Big|\,\cP,\xi\Bigr)\\
			&\quad-\PP\Bigl(\bigcup_{j\in\cV}\cC_j^1\,\Big|\,\cP,\xi\Bigr)
			-\PP(\mathcal G^c\mid\cP,\xi)-\PP(\cB\mid\cP,\xi)\\
			&\ge(1-e^{-\lr/4})e^{-\lc}-M\lc/K\\
			&\quad-(3K+M)\varepsilon_1(L,K)-\varepsilon_2(L,K)-\varepsilon_3(L,K).
		\end{align*}

		Next, we show that \eqref{eq:target-event} holds on \(\mathcal J\).
		Note that \(\mathcal J\subseteq\mathcal G\cap\cB^c\). Hence all starting
		conditions in \eqref{eq:comparisons} hold on \(\mathcal J\). On
		\(\mathcal J\), there exists \(j\le K\) such that \(\cR_j\) occurs.
		Since \([u_{j-1}/h,u_j/h]\subseteq[0,1/(4h)]\), \eqref{eq:comparisons}
		yields
		\[
		\max_{0\le s\le1/(4h)}Z_s^1
		\ge\max_{0\le s\le\Delta_j/h}Z^1_{u_{j-1}/h+s}
		\ge\max_{0\le s\le\Delta_j/h}R_j(s)\ge2L .
		\]
		On the \(j\)-th interval, \(Z^2\) is bounded by \(C_j^2\) for every
		\(j\in\{1,\ldots,2K\}\). On \(\mathcal J\), all these trials stay below
		\(L\). Since there are only finitely many intervals, we obtain
		\[
		\max_{0\le s\le(1-\sigma)/h}Z_s^2
		=\max_{1\le j\le2K}\max_{0\le s\le\Delta_j/h}Z^2_{u_{j-1}/h+s}<L .
		\]
		By the definition of \(\cB\), \(Z^1\) and \(Z^2\) stay
		above \(-2L\) on \(\mathcal J\), and \eqref{eq:target-event} holds on \(\mathcal J\).

		We now return to the original solutions. Recall that \([-2L,2L]\) lies
		inside the microscopic platform. By local pathwise uniqueness,
		\(X^1_{\sigma+hs}=r+hZ_s^1\) up to the first time at which \(Z^1\) hits
		\(2L\). The process \(Z^2\) stays in \((-2L,L)\), where \(m=g_L\).
		Hence \(X^2_{\sigma+hs}=r+hZ_s^2\) for all \(0\le s\le(1-\sigma)/h\).
		Consequently, on \(\mathcal J\),
		\[
		X^1_t=\yrel\ \text{for some }t\in[\sigma,\sigma+1/4],\qquad
		X_1^2<r+hL .
		\]

		It remains to consider the first solution after its release. Put
		\[
		\tau=\inf\{t\in[\sigma,1]:X_t^1=\yrel\}\wedge(\sigma+1/4).
		\]
		Given \((\cP,\xi)\), the process \((W^1_{\sigma+s}-W^1_\sigma)_{s\le1-\sigma}\)
		is a Brownian motion with respect to its natural filtration. Moreover,
		\(X^1_{\sigma+\cdot}\) is adapted to this filtration, and \(\tau-\sigma\)
		is a stopping time. Let
		\begin{align*}
			A_1&=\bigl\{X^1_\tau=\yrel,\ X^1_{\tau+s}\ne\yout\ \text{for all }s\in[0,4d]\bigr\},\\
			A_2&=\Bigl\{\sup_{\sigma\le t\le1}|W^1_t-W^1_\sigma|>h^{-1/4}\Bigr\}.
		\end{align*}
		Since \(\tau+4d\le\sigma+1/4+4d<1\), Lemma~\ref{lem:solution-map}(iii)
		at \(\tau-\sigma\) and Lemma~\ref{lem:advance}(i) yield
		\begin{align*}
			\PP(A_1\mid\cP,\xi)&\le e^{-2(L-1)}+\PP\Bigl(\sup_{s\le4d}|B_s|>h^{-1/4}\Bigr),\\
			\PP(A_2\mid\cP,\xi)&\le\PP\Bigl(\sup_{s\le1}|B_s|>h^{-1/4}\Bigr).
		\end{align*}
		Hence \(\PP(A_1\mid\cP,\xi)+\PP(A_2\mid\cP,\xi)\le e^{-2(L-1)}+2\PP(\sup_{s\le1}|B_s|>h^{-1/4})=:\varepsilon_4(L)\).
		On \(\mathcal J\setminus(A_1\cup A_2)\), the first solution reaches
		\(\yout\) by time one. By Lemma~\ref{lem:advance}(ii), it then stays
		above \(r+d\) until time one. Since \(X_1^2<r+hL\), we obtain
		\(|X_1^1-X_1^2|>d-hL>d/2\). Consequently,
		\begin{align*}
			\PP\bigl(|X_1^1-X_1^2|\ge d/2\bigm|\cP,\xi\bigr)
			&\ge\PP(\mathcal J\mid\cP,\xi)-\PP(A_1\mid\cP,\xi)-\PP(A_2\mid\cP,\xi)\\
			&\ge(1-e^{-\lr/4})e^{-\lc}-M\lc/K-\varepsilon(L,K,M),
		\end{align*}
		where \(\varepsilon(L,K,M)=(3K+M)\varepsilon_1(L,K)+\varepsilon_2(L,K)+\varepsilon_3(L,K)+\varepsilon_4(L)\).
		We now choose
		\begin{equation}\label{eq:constants-local}
			c_0=\tfrac14(1-e^{-\lr/4})e^{-\lc},
			\qquad K=\Bigl\lceil\frac{2M\lc}{c_0}\Bigr\rceil .
		\end{equation}
		Then \(M\lc/K\le c_0/2\), and the lower bound is at least
		\(7c_0/2-\varepsilon(L,K,M)\). Let \(d\), \(M\) and \(K\) be fixed. Then \(\varepsilon(L,K,M)\to0\)
		as \(L\to\infty\). None of these terms depends on the
		algorithm, the seed, the stopped path on \(\{X_\sigma=r\}\), the point
		\(r\) or the coefficients outside the platform. We may therefore choose
		\(L_0(d,M)>2\) so large that, for every \(L\ge L_0(d,M)\), the total
		error \(\varepsilon(L,K,M)\) is at most \(5c_0/2\) and
		\[
		2hL<d/4,\qquad 4d-h^{1/4}>2d,\qquad 2h^{1/4}<d .
		\]
		Consequently, \eqref{eq:local-separation} holds almost surely on
		\(\{X_\sigma=r\}\). Finally, \(c_0\) depends only on the rates in
		Proposition~\ref{prop:clocks}, and hence only on \(m\) and \(\rho\),
		which completes the proof.
	\end{proof}

	\begin{remark}\label{rem:mechanism}
		For \(j\le K\), the release trial \(R_j\) and the confinement trial \(C_j^1\) are driven by the same path \(V_j^1(hs)/\sqrt h\). Their initial values satisfy \(R_j(0)=-\mu_L<\mu_L=C_j^1(0)\), and \(g_L-\eta=m-\eta\le m+\eta\) on \((-\infty,L]\). Until \(R_j\) first hits \(L\) it solves the equation with drift \(m-\eta\), so Lemma~\ref{lem:comparison} gives \(R_j\le C_j^1\) up to that time. By continuity,
		\[
		\cR_j\subseteq\Bigl\{\max_{s\le\Delta_j/h}R_j(s)\ge L\Bigr\}\subseteq\cC_j^1 .
		\]
		On \(\mathcal J\) some \(\cR_j\) occurs, while \(\cC_j^1\) does not occur for \(j\in\cV\). Therefore
		\[
		\mathcal J\subseteq\bigcup_{j\in\{1,\ldots,K\}\setminus\cV}\cR_j ,
		\]
		that is, on \(\mathcal J\) at least one successful release trial takes place in an interval whose interior is not evaluated within the first \(M\) evaluations.
	\end{remark}

	\section{Arrival probabilities for the wells}\label{sec:arrival}

	In this section, we prove Proposition~\ref{prop:arrival}. In contrast
	to Proposition~\ref{prop:local}, the arrival probability depends on the
	coefficients at all earlier wells. Moreover, it has to be bounded from
	below before the scales \(L_i\) are chosen.

	\subsection{Passage estimates for \texorpdfstring{\(a=1\)}{a=1}}\label{sec:transit}

	For a standard Brownian motion \(B\), \(t,k>0\) and \(y\ge0\), put
	\[
	\alpha(t,k)=\PP\Bigl(\sup_{0\le s\le t}|B_s|<k\Bigr),\qquad
	\alpha_+(t,k,y)=\PP\Bigl(\min_{0\le s\le t}B_s>-k,\ B_t>y\Bigr).
	\]
	For the subsequent passage estimates, we need the following
	positivity result.

	\begin{lemma}\label{lem:alpha}
		Both \(\alpha(t,k)\) and \(\alpha_+(t,k,y)\) are strictly positive.
	\end{lemma}

	\begin{proof}
		By the reflection principle \cite[Chapter~2]{mortersperes}, we have
		\[
		\alpha_+(t,k,y)=\frac{1}{\sqrt{2\pi t}}\int_y^\infty
		\Bigl(e^{-v^2/(2t)}-e^{-(v+2k)^2/(2t)}\Bigr)\,dv>0.
		\]
		To show that \(\alpha(t,k)>0\), put \(\tau=\inf\{s\ge0:|B_s|=k\}\) and
		\(f(x)=\cos(\pi x/(2k))\). Then \(f(\pm k)=0\) and
		\(f''=-\pi^2f/(4k^2)\). By It\^o's formula and the boundedness of
		\(f'\), we obtain
		\[
		1=\EE\bigl[e^{\pi^2(t\wedge\tau)/(8k^2)}f(B_{t\wedge\tau})\bigr]
		\le e^{\pi^2t/(8k^2)}\,\PP(\tau>t),
		\]
		where we have used \(f(B_\tau)=0\) on \(\{\tau\le t\}\) and
		\(0\le f\le1\). Consequently,
		\(\alpha(t,k)=\PP(\tau>t)\ge e^{-\pi^2t/(8k^2)}>0\).
	\end{proof}

	For the rest of this section, let \(\PP_x\) denote the law of
	the solution of \eqref{eq:sde} with initial value \(x\) and the
	unscaled coefficients from Section~\ref{sec:coefficients}.
	We write \(\cT_y\) for the first hitting time of \(y\).
	By Lemma~\ref{lem:solution-map}(iii), the following estimates
	also apply to the solution restarted at a finite stopping time
	\(\tau\), conditionally on \(\cF_\tau\).

	\begin{lemma}\label{lem:transit}
		Assume that \(a,b\) satisfy \eqref{eq:coef-bounds} and that
		\(a=1\) on an interval \(J\). Let \(X\) be the solution of
		\eqref{eq:sde} with initial value \(x\in J\) and driving standard
		Brownian motion \(B\), and put
		\(\tau_J=\inf\{s\ge0:X_s\notin J^\circ\}\). Then the following
		assertions hold for every \(t,k>0\).
		\begin{enumerate}
			\item[(i)] On \(\{\sup_{0\le s\le t}|B_s|<k\}\), we have
			\begin{equation}\label{eq:transit-displacement}
				X_s\ge x+\tfrac34e^{-k/2}s-k,
				\qquad 0\le s\le t\wedge\tau_J,\quad\text{a.s.}
			\end{equation}
			\item[(ii)] If \(J=[x-2k,y]\), \(y>x\) and \(b\ge b_*>0\) on \(J\),
			then \(\PP_x(\cT_y\le t)\ge\alpha_+(t,k,(y-x)/b_*)\).
		\end{enumerate}
	\end{lemma}

	\begin{proof}
		Put \(\Phi(x)=\int_0^x dv/b(v)\). Since \(0<b\le1\), the map \(\Phi\) is an increasing diffeomorphism of \(\R\) onto \(\R\),
		and \(\Phi^{-1}\) is \(1\)-Lipschitz. By It\^o's formula, a localization argument and continuity, we have
		\begin{equation}\label{eq:lamperti-transit}
			\Phi(X_s)=\Phi(x)+B_s+\int_0^s\Bigl(\frac{1}{b(X_v)}-\frac12b'(X_v)\Bigr)\,dv,
			\qquad 0\le s\le\tau_J.
		\end{equation}

		\medskip\noindent\emph{Proof of (i).}
		Put \[Y_s=\Phi^{-1}(\Phi(X_s)-B_s), \qquad 0\le s\le\tau_J.\] On \(\{\sup_{0\le s\le t}|B_s|<k\}\), we have
		\(|X_s-Y_s|\le|B_s|<k\) for \(s\in[0,t\wedge\tau_J]\). By \eqref{eq:lamperti-transit}, \(Y\) is
		absolutely continuous with \(Y_0=x\), and for every
		\(s\in[0,\tau_J]\),
		\[
		\dot Y_s=b(Y_s)\Bigl(\frac1{b(X_s)}-\frac12b'(X_s)\Bigr)
		\ge\frac34\,\frac{b(Y_s)}{b(X_s)} .
		\]
		Note that \(\frac{d}{dz}\log b(\Phi^{-1}(z))=b'(\Phi^{-1}(z))\). Together with \(\|b'\|_\infty\le1/2\) and
		\(\Phi(Y_s)-\Phi(X_s)=-B_s\), this yields
		\(|\log(b(Y_s)/b(X_s))|\le k/2\). Inserting this bound into the lower bound for \(\dot Y_s\), we obtain
		\(\dot Y_s\ge\tfrac34e^{-k/2}\) for  every
		\(s\in[0,t\wedge\tau_J]\).
		we conclude that, on \(\{\sup_{s\le t}|B_s|<k\}\),
		\[
		X_s\ge Y_s-k\ge x+\tfrac34e^{-k/2}s-k,
		\qquad s\in[0,t\wedge\tau_J],\quad\text{a.s.},
		\]
		which is \eqref{eq:transit-displacement}.

		\medskip\noindent\emph{Proof of (ii).}
		Using \(b\le1\) and \(\|b'\|_\infty\le1/2\) in
		\eqref{eq:lamperti-transit}, we obtain
		\[
		\Phi(X_s)-\Phi(x)\ge B_s+\frac s2,\qquad s\in[0,\tau_J],\quad\text{a.s.}
		\]
		Moreover, \(b\le1\) on \(\R\) and \(b\ge b_*\) on \(J\), so that we have
		\[
		\Phi(x-2k)-\Phi(x)\le-2k,\qquad
		\Phi(y)-\Phi(x)\le\frac{y-x}{b_*}.
		\]
		Put
		\[
		E=\Bigl\{\min_{0\le s\le t}B_s>-k,\ B_t>\frac{y-x}{b_*}\Bigr\}.
		\]
		On \(E\), we have
		\[
		\Phi(X_s)-\Phi(x)>-k>\Phi(x-2k)-\Phi(x),
		\qquad 0\le s\le t\wedge\tau_J,
		\]
		so that \(X_s>x-2k\) for all \(s\in[0,t\wedge\tau_J]\).
		If the solution has not reached \(y\) by time \(t\), then
		\(\tau_J>t\), and we have
		\[
		\Phi(X_t)-\Phi(x)\ge B_t+\frac t2
		>\frac{y-x}{b_*}\ge\Phi(y)-\Phi(x).
		\]
		By the monotonicity of \(\Phi\), we obtain \(X_t>y\), which
		contradicts \(\cT_y>t\) by the continuity of \(X\).
		Taking probabilities yields
		\[
		\PP_x(\cT_y\le t)\ge\PP(E)
		=\alpha_+\bigl(t,k,(y-x)/b_*\bigr).
		\]
	\end{proof}

	\subsection{Proof of Proposition~\ref{prop:arrival}}

\begin{figure}[t]
		\centering
		\includegraphics[width=\linewidth]{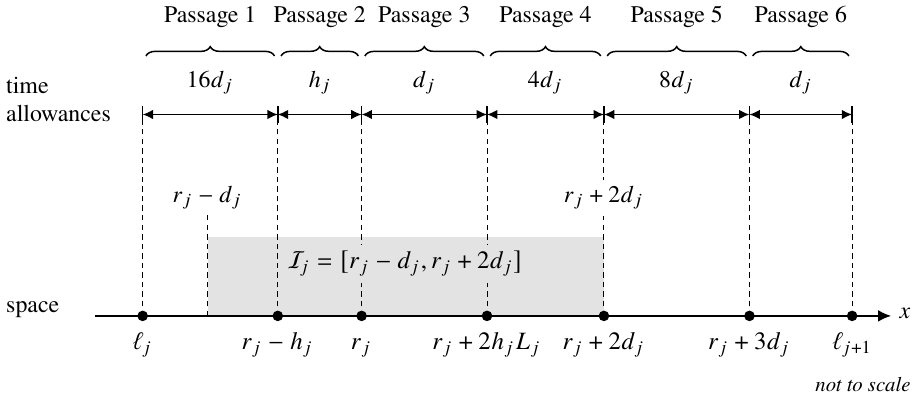}
		\caption{The six passages from \(\ell_j\) to \(\ell_{j+1}\)
			and their time allowances (not to scale).}
		\label{fig:passages}
	\end{figure}

	For \(j\ge1\), put \(\ell_j=r_j-2d_j\). The solution first moves from
	zero to \(\ell_1\). Afterwards, it passes the wells one after another,
	using the ordered positions
	\[
	\ell_j<r_j-h_j<r_j<r_j+2h_jL_j<r_j+2d_j<r_j+3d_j<\ell_{j+1}.
	\]
	The passages from \(r_j\) to \(r_j+2h_jL_j\) and from \(r_j+2h_jL_j\)
	to \(r_j+2d_j\) release the solution from the \(j\)-th well and carry
	it to the right end of the platform. Note that \(r_j+3d_j\) lies at
	distance \(d_j\) beyond the platform. This yields a lower bound for
	\(b\) on the way to the next well which does not depend on \(h_j\).
	The six passages and their time allowances are shown in
	Fig.~\ref{fig:passages}.

	\begin{proof}[\textbf{Proof of Proposition~\ref{prop:arrival}}]
		\mbox{} \\
		\emph{Step 1: lower bounds for the passage probabilities.}
		For each passage, we assign a time allowance and derive a lower
		bound for the probability of completing it within that time.
		Let \(j\ge1\) and assume that \(L_j\) is sufficiently large,
		depending only on \(d_j\), such that
		\[
		3h_j<d_j,\qquad 2h_jL_j<d_j/4,\qquad 2h_j^{1/4}<d_j.
		\]

		\smallskip\noindent\emph{Passage 1: from \(\ell_j\) to \(r_j-h_j\) in time \(16d_j\).}
		Note that \(a=1\) on \(J=[\ell_j-d_j/2,r_j-h_j]\).
		On \(\{\sup_{s\le16d_j}|B_s|<d_j/4\}\),
		Lemma~\ref{lem:transit}(i) with \(k=d_j/4\) excludes an exit
		through the lower endpoint by time \(16d_j\).
		If \(\cT_{r_j-h_j}>16d_j\), then \(\tau_J>16d_j\),
		and \eqref{eq:transit-displacement} gives
		\[
		X_{16d_j}>\ell_j+4d_j-d_j/4>r_j-h_j,
		\]
		where we have used \(\tfrac34e^{-d_j/8}>1/4\).
		This is a contradiction, and we obtain
		\[
		\PP_{\ell_j}(\cT_{r_j-h_j}\le16d_j)
		\ge q_{j,1}:=\alpha(16d_j,d_j/4).
		\]
		\smallskip\noindent\emph{Passage 2: from \(r_j-h_j\) to \(r_j\) in time \(h_j\).}
		Let \(Z\) solve the microscopic equation with drift \(g_{L_j}\)
		and initial value \(-1\), driven by the rescaled Brownian motion
		\(B\) in \eqref{eq:micro}. Since \(|g_{L_j}|\le1\), on the event
		\(\{\min_{0\le s\le1}B_s>-1,\ B_1>2\}\) we have
		\[
		Z_s\ge-1-s+B_s>-3,\qquad 0\le s\le1.
		\]
		In particular, \(Z_1\ge-2+B_1>0\). By the continuity of \(Z\),
		we have \(H_0\le1\) and \(Z_s\in(-3,0]\) for \(0\le s\le H_0\).
		Since \(3h_j<d_j\), we have \([r_j-3h_j,r_j]\subset\cI_j\).
		By local pathwise uniqueness and \eqref{eq:micro},
		\(\cT_{r_j}=h_jH_0\le h_j\) on this event.
		Taking probabilities yields
		\[
		\PP_{r_j-h_j}(\cT_{r_j}\le h_j)
		\ge q_{j,2}:=\alpha_+(1,1,2).
		\]

		\smallskip\noindent\emph{Passage 3: from \(r_j\) to \(r_j+2h_jL_j\) in time \(d_j\).}
		As in Section~\ref{sec:coupling}, let \(Z^1\) and \(Z^3\) be the
		microscopic processes with drifts \(g_{L_j}\) and \(m\), respectively,
		started at zero and driven by the same rescaled Brownian motion.
		By Lemma~\ref{lem:comparison}, we have \(Z^3\le Z^1\).
		On the event
		\[
		\Bigl\{\max_{s\le d_j/h_j}Z_s^1\ge2L_j,\
		\min_{s\le1/h_j}Z_s^3>-2L_j\Bigr\},
		\]
		\(Z^1\) stays in \([-2L_j,2L_j]\) until it hits \(2L_j\).
		Since \([r_j-2h_jL_j,r_j+2h_jL_j]\subset\cI_j\), local
		pathwise uniqueness and \eqref{eq:micro} give
		\[
		\PP_{r_j}(\cT_{r_j+2h_jL_j}\le d_j)
		\ge\PP_0^{g_{L_j}}(h_jH_{2L_j}\le d_j)
		-\PP_0^m(H_{-2L_j}\le1/h_j).
		\]
		By \eqref{eq:clock-limit} and \eqref{eq:clock-confinement},
		the right-hand side converges to \(1-e^{-\lr d_j}\) as
		\(L_j\to\infty\). For all sufficiently large \(L_j\), we obtain
		\[
		\PP_{r_j}(\cT_{r_j+2h_jL_j}\le d_j)
		\ge q_{j,3}:=\tfrac12(1-e^{-\lr d_j})>0.
		\]
		\smallskip\noindent\emph{Passage 4: from \(r_j+2h_jL_j\) to \(r_j+2d_j\) in time \(4d_j\).}
		For this passage, we apply Lemma~\ref{lem:advance}(i) with
		\(r=r_j\), \(d=d_j\) and \(h=h_j\) to obtain
		\[
		\PP_{r_j+2h_jL_j}(\cT_{r_j+2d_j}\le4d_j)
		\ge 1-e^{-2(L_j-1)}
		-\PP\Bigl(\sup_{0\le s\le4d_j}|B_s|>h_j^{-1/4}\Bigr).
		\]
		Since \(h_j=e^{-2L_j}\), both error terms on the right-hand side
		tend to zero as \(L_j\to\infty\). For all sufficiently large \(L_j\),
		we have
		\[
		\PP_{r_j+2h_jL_j}(\cT_{r_j+2d_j}\le4d_j)
		\ge q_{j,4}:=\frac12.
		\]

		\smallskip\noindent\emph{Passage 5: from \(r_j+2d_j\) to \(r_j+3d_j\) in time \(8d_j\).}
		Note that \(a=1\) on \(J=[r_j+3d_j/2,r_j+3d_j]\).
		Applying Lemma~\ref{lem:transit}(i) with \(k=d_j/4\) as in Passage~1,
		we obtain \(\cT_{r_j+3d_j}\le8d_j\) on
		\(\{\sup_{0\le s\le8d_j}|B_s|<d_j/4\}\).
		Taking probabilities yields
		\[
		\PP_{r_j+2d_j}(\cT_{r_j+3d_j}\le8d_j)
		\ge q_{j,5}:=\alpha(8d_j,d_j/4).
		\]

		\smallskip\noindent\emph{Passage 6: from \(r_j+3d_j\) to \(\ell_{j+1}\) in time \(d_j\).}
		Note that \(a=1\) on \(J=[r_j+5d_j/2,\ell_{j+1}]\).
		The distances from \(J\) to \(\cI_j\) and \(\cI_{j+1}\) are
		\(d_j/2\) and \(d_{j+1}\), respectively, whereas all other
		platforms are at distance greater than \(3\) from \(J\).
		By the definition of \(b\) and the monotonicity of \(\psi\),
		we have
		\[
		b(x)\ge b_{*,j}:=\min\{1,\psi(d_j/2),\psi(d_{j+1})\}>0,
		\qquad x\in J.
		\]
		Applying Lemma~\ref{lem:transit}(ii) with \(k=d_j/4\), we obtain
		\[
		\PP_{r_j+3d_j}(\cT_{\ell_{j+1}}\le d_j)\ge q_{j,6}
		:=\alpha_+\Bigl(d_j,\frac{d_j}4,
		\frac{\ell_{j+1}-r_j-3d_j}{b_{*,j}}\Bigr).
		\]

		\smallskip\noindent\emph{Initial passage: from \(0\) to \(\ell_1\) in time \(1/16\).}
		Note that \(a=1\) on \(J=[-1,\ell_1]\) and that
		\(b(x)\ge\min\{1,\psi(d_1)\}>0\) for \(x\in J\).
		Applying Lemma~\ref{lem:transit}(ii) with \(k=1/2\), we obtain
		\[
		\PP_0(\cT_{\ell_1}\le1/16)\ge q_0
		:=\alpha_+\Bigl(\frac1{16},\frac12,\frac{\ell_1}{\min\{1,\psi(d_1)\}}\Bigr).
		\]

		By Lemma~\ref{lem:alpha} and the above definitions, the lower bounds
		\(q_0,q_{j,1},\ldots,q_{j,6}\) are strictly positive. For each \(j\ge1\), choose \(\Lambda_j>2\), depending
		only on \(d_j,m,\rho,\psi\), such that the three inequalities at the
		beginning of Step~1 and the estimates in Passages~3 and~4 hold
		for all \(L_j\ge\Lambda_j\).

		\medskip\noindent\emph{Step 2: combining the passages.}
		In order to multiply the bounds of Step~1, we restart the solution at
		stopping times. Consider a passage which starts at a stopping time
		\(\tau\) at its initial position, with target \(y\) and allowance \(t\).
		Put
		\[
		\tau'=\inf\{s\ge\tau:X_s=y\}\wedge(\tau+t).
		\]
		The current passage succeeds on the event
		\(\{X_{\tau'}=y\}\in\cF_{\tau'}\).
		Let \(A\) be the event that all preceding passages succeed.
		Since the successive stopping times are nondecreasing,
		we have \(A\in\cF_\tau\).
		Let \(q\) be the lower bound of Step~1 for the current passage. By
		Lemma~\ref{lem:solution-map}(iii), we have
		\(\PP(X_{\tau'}=y\mid\cF_\tau)\ge q\) on \(A\), and hence
		\[
		\PP\bigl(A\cap\{X_{\tau'}=y\}\bigr)
		=\EE\bigl[\mathbf 1_A\,\PP(X_{\tau'}=y\mid\cF_\tau)\bigr]\ge q\,\PP(A).
		\]
		A complete passage through the \(i\)-th well and on to \(\ell_{i+1}\)
		takes at most \(16d_i+h_i+d_i+4d_i+8d_i+d_i\le31d_i\). In order to
		reach \(r_j\), we need all six passages at each earlier well and the
		first two passages at the \(j\)-th well. The total time is therefore at
		most
		\[
		\frac1{16}+31\sum_{i=1}^\infty d_i=\frac1{16}+31\cdot2^{-20}<\frac14 .
		\]
		Put
		\[
		p_j=q_0\Bigl(\prod_{i=1}^{j-1}\prod_{k=1}^{6}q_{i,k}\Bigr)q_{j,1}q_{j,2}>0 .
		\]
		By repeated conditioning at the successive stopping times, we obtain
		\[
		\PP(X_t=r_j\text{ for some }t\in[0,1/4])\ge p_j.
		\]
		Since \(p_j\) depends only on the widths, the positions \(r_i=10i\)
		and the functions \(m,\rho,\psi\), the above estimate holds for
		every choice of \(L_i\ge\Lambda_i\), \(i\ge1\).
	\end{proof}

	\section{Discussion}\label{sec:discussion}

	\subsection{An upper bound under a bounded drift-to-diffusion ratio}
	\label{sec:upper}

	Consider the SDE \eqref{eq:sde} with smooth bounded
	coefficients \(a,b\) and assume that
	\[
	b>0,\qquad \|b'\|_\infty<\infty,\qquad
	\|a/b\|_\infty<\infty.
	\]
	Note that the last condition is satisfied if \(\inf_{\R}b>0\).
	We show that under these assumptions arbitrarily slow
	convergence cannot occur.

	Consider the Lamperti transformation
	\[
	\Phi(x)=\int_0^x\frac{1}{b(y)}\,dy.
	\]
	Since \(\Phi'\ge 1/\|b\|_\infty\), \(\Phi\) is an increasing
	diffeomorphism from \(\R\) onto \(\R\) and its inverse is
	Lipschitz continuous with Lipschitz constant \(\|b\|_\infty\).
	By It\^o's formula, \(Y_t=\Phi(X_t)\) satisfies
	\[
	dY_t=\Bigl(\frac{a}{b}-\frac12b'\Bigr)(\Phi^{-1}(Y_t))\,dt
	+dW_t,\qquad Y_0=0.
	\]
	Under the above assumptions, the drift coefficient of \(Y\) is bounded.
	Consider the Euler--Maruyama scheme with \(Y^{(n)}_0=0\),
	\[
	Y^{(n)}_{k+1}
	=Y^{(n)}_k+n^{-1}\Bigl(\frac{a}{b}-\frac12b'\Bigr)
	\bigl(\Phi^{-1}(Y^{(n)}_k)\bigr)
	+W_{(k+1)/n}-W_{k/n},\qquad 0\le k<n.
	\]
	By \cite[Theorem~1.2]{dareiotis}, for every \(\gamma\in(0,1)\)
	there exists a constant \(C_\gamma>0\), independent of \(n\),
	such that
	\[
	\EE|Y_1-Y^{(n)}_n|^2\le C_\gamma n^{-1+\gamma}.
	\]
	Using the Lipschitz continuity of \(\Phi^{-1}\), we obtain
	\[
	\begin{aligned}
		e_n^{\rm fix}(a,b)
		&\le \EE\bigl|\Phi^{-1}(Y_1)
		-\Phi^{-1}(Y^{(n)}_n)\bigr|\\
		&\le \|b\|_\infty C_\gamma^{1/2}
		n^{-(1-\gamma)/2}.
	\end{aligned}
	\]
	Hence every strong convergence order below \(1/2\)
	can be achieved by equidistant evaluations of \(W\).

	For the coefficients constructed in
	Section~\ref{sec:coefficients}, we have
	\[
	\frac{a(x)}{b(x)}-\frac12b'(x)
	=\frac{1}{\sqrt{h_j}}
	\]
	at any \(x\in\cI_j\) with \(a(x)=1\).
	Since \(h_j\to0\), both \(a/b\) and the drift coefficient of \(Y\)
	are unbounded.
	Moreover, the spatial scaling in the proof of
	Theorem~\ref{thm:main} preserves this property since
	\[
	\frac{a^{(\Gamma)}(\Gamma x)}{b^{(\Gamma)}(\Gamma x)}
	=\frac{a(x)}{b(x)},\qquad
	(b^{(\Gamma)})'(\Gamma x)=b'(x).
	\]

	Note, however, that the condition \(\inf_{\R}b=0\)
	alone does not imply slow convergence.
	As an example, consider
	\[
	X_t=\operatorname{arsinh}(W_t).
	\]
	By It\^o's formula, \(X\) is a solution of \eqref{eq:sde}
	with
	\[
	b(x)=\operatorname{sech}x,\qquad
	a(x)=-\frac12\operatorname{sech}^2x\tanh x
	=\frac12b(x)b'(x).
	\]
	Clearly, \(b>0\) and \(\inf_{\R}b=0\).
	From \(b'=-b\tanh\) and \((\tanh)'=b^2\), we also obtain
	\(\|b^{(k)}\|_\infty<\infty\) for every \(k\ge1\).
	In this case, \(a/b-b'/2=0\), and \(X_1\) can be recovered
	exactly from a single evaluation \(W_1\).
	\subsection{Growth of the drift derivative}
	\label{sec:linear-growth}

	In \cite{adaptivegap}, M\"uller-Gronbach and Yaroslavtseva studied sub-polynomial convergence rates for SDEs with first derivatives of the coefficients of at most linear growth.

	By the mean value theorem, there exists a point \(x_j\) in the barrier of the \(j\)-th well such that \(a'(x_j)=2/h_j\). The condition \(|a'(x)|\le C(1+|x|)\) would therefore require \(|x_j|\ge 2/(Ch_j)-1\). However, the proof of Proposition~\ref{prop:arrival} relies on fixing the locations of the wells independently of their microscopic scales. Our construction therefore does not cover this growth condition.

	We are currently investigating whether there is a critical growth exponent of \(a'\) for arbitrarily slow strong approximation in the scalar case.

	\subsection{Evaluation at stopping times}

	In our class of adaptive algorithms, each evaluation time
	is determined by the random seed and the preceding
	observations of \(W\).
	In particular, the next evaluation time is measurable
	with respect to the observation filtration
	\(\mathcal G_k=\sigma(\xi,D_k)\).
	We now show that the lower bound may fail if arbitrary
	stopping times of the Brownian filtration are available
	at no cost.

	Fix \(\kappa\in(0,1)\), put \(t_0=1-\kappa\) and define
	\[
	\tau=t_0+\kappa
	\Bigl(\frac12+\frac1\pi\arctan X_{t_0}\Bigr).
	\]
	Clearly, \(\tau\) is a stopping time with values in
	\((t_0,1)\).
	Indeed, \(\{\tau\le s\}=\emptyset\) for \(s<t_0\),
	and \(\{\tau\le s\}\in\mathcal F_{t_0}\subseteq
	\mathcal F_s\) for \(s\ge t_0\).

	From the value of \(\tau\) alone, we recover
	\[
	X_{t_0}
	=\tan\Bigl(\pi
	\Bigl(\frac{\tau-t_0}{\kappa}-\frac12\Bigr)\Bigr).
	\]
	Using \(X_{t_0}\) as an approximation of \(X_1\),
	we obtain by the It\^o isometry
	\[
	\EE|X_1-X_{t_0}|
	\le \|a\|_\infty\kappa
	+\|b\|_\infty\sqrt{\kappa}.
	\]
	Letting \(\kappa\downarrow0\), we conclude that the
	infimum of the mean absolute error over all such
	approximations is zero.

	\subsection{The role of the dimension}

	Two parts of our proof rely on the scalar structure
	of \eqref{eq:sde}.
	First, we use the scale function to compute the
	hitting probabilities in \eqref{eq:clock-success}
	and establish the exponential exit law.
	Second, we use the comparison result in
	Lemma~\ref{lem:comparison} to compare the solutions
	driven by the coupled paths with the corresponding
	trial processes.
	These arguments do not extend directly to general
	multidimensional SDEs.

	On the other hand, by adding components with zero coefficients to \eqref{eq:sde}, we obtain the same lower error bounds in any dimension \(d\ge2\). In particular, our result extends the previously known arbitrarily slow convergence result for adaptive methods from dimensions \(d\ge4\) to all dimensions \(d\ge1\).

\end{document}